\documentclass[11pt,a4paper]{article}
\usepackage[margin=25mm]{geometry}
\usepackage{amsmath,amssymb,amsthm}
\usepackage{tikz}
\usepackage[hidelinks]{hyperref}
\hypersetup{pdftitle={A linear threshold for embedding trees with few leaves in tournaments},
 pdfsubject={Oriented trees in tournaments},pdfkeywords={tournament, oriented tree, unavoidability, median order}}
\numberwithin{equation}{section}
\newtheorem{theorem}{Theorem}[section]
\newtheorem{lemma}[theorem]{Lemma}
\newtheorem{corollary}[theorem]{Corollary}

\newcommand{\exc}{\operatorname{exc}}
\newcommand{\step}[1]{\par\smallskip\noindent\textbf{#1.}\enspace}
\newcommand{\HH}{\mathcal H}
\newcommand{\QQ}{\mathcal Q}

\newcommand*{\FundingText}{}
\newcommand*{\AcknowledgementText}{}
\newcommand*{\InterestText}{}

\title{A linear threshold for embedding trees\\with few leaves in tournaments}
\author{Gengtao Liu\quad Yunshu Gao\thanks{Corresponding author: gysh2004@gmail.com}\\
	\small School of Mathematics and Statistics, Ningxia University,\\
	\small Yinchuan, 750021, China}
\date{}
\begin{document}
\maketitle

\begin{abstract}
For an oriented tree $T$ of order $n$ with $k\ge 2$ leaves, let
$u(T)$ be the least integer $m$ such that every tournament of
order $m$ contains $T$. Benford and Montgomery proved that
$u(T)\le n+k-2$ whenever $n$ is sufficiently large in terms of
$k$. We show that $n\ge Ck$ suffices for some absolute constant
$C$, as they suggested.
We also show that if $T$ contains a subtree with $\ell\ge2$
leaves and maximum degree $o(k)$, then $u(T)\le n+k-\ell+o(k)$
as $k\to\infty$, uniformly in $n$. We further obtain a necessary
condition for near equality in terms of the distribution and
orientation of the leaf edges.
\end{abstract}


\section{Introduction}
A tournament is an orientation of a complete graph. For an oriented
forest $F$, let $u(F)$ denote the least integer $m$ such that every
tournament of order $m$ contains a copy of $F$. Here the order of
a graph is its number of vertices, and an embedding is an injection
preserving edge directions. Throughout, $T$ is an oriented tree of
order $n$ with $k\ge2$ leaves. Degrees and leaves refer to the
underlying tree.

Sumner's universal tournament conjecture asserts that $u(T)\le 2n-2$
for $n\ge2$. K\"uhn, Mycroft and Osthus~\cite{KMO} proved the
conjecture for all sufficiently large $n$. The out-star shows why
$2n-2$ is needed in general, since every vertex of a regular
tournament of order $2n-3$ has out-degree $n-2$. At the other extreme,
Havet and Thomass\'e~\cite{HT} proved that $u(T)=n$ for every
oriented path of order $n\ge8$. For trees with three leaves,
C\'eroi and Havet~\cite{CH} proved that $u(T)\le n+1$ for $n\ge5$.

How does $u(T)-n$ depend on the number of leaves?
H\"aggkvist and Thomason~\cite{HaT} showed that this difference
can be bounded in terms of $k$ alone. Havet and Thomass\'e
conjectured that $k-1$ extra vertices always suffice
(see Havet~\cite{Havet03}). Dross and Havet~\cite{DH} obtained
the bound $u(T)\le n+O(k^2)$, which Benford and
Montgomery~\cite{BM} improved to $n+O(k)$.

For $k=2,3$ the results above give $u(T)\le n+k-2$ for large $n$.
Dross and Havet~\cite{DH} conjectured that the same bound holds
for each $k$ provided $n\ge n_0(k)$. Benford and
Montgomery~\cite{BM} proved this with $n_0(k)=k^{O(k)}$ and
suggested that $n_0(k)$ could be taken linear in $k$
(see also Stein~\cite{Stein}). Our first result confirms their suggestion.

\begin{theorem}\label{thm:linear}
There exists an absolute constant $C$ such that, for all integers
$k\ge2$ and $n\ge Ck$, every tournament of order $n+k-2$ contains
a copy of every oriented tree of order~$n$ with~$k$~leaves.
\end{theorem}

Thus the bound holds even when $k$ is a small fixed positive
fraction of $n$. The following example of Benford and
Montgomery~\cite{BM} shows that $n+k-2$ is best possible.
For $n\ge k+1$, take a directed path of order $n-k+1$ ending
at $x$ and add $k-1$ leaves dominated by $x$.

Let $G$ be a tournament of order $n+k-3$ with parts $A,B$ of
orders $n-k$ and $2k-3$, respectively. Take $G[B]$ regular
and direct all edges between the parts from $A$ to $B$. Every
vertex of $B$ has out-degree $k-2$ in $G$. Thus any embedding
would place $x$ in $A$ and hence the entire path in $A$, which
has one vertex too few.

\subsection{The distribution of the leaves}
In this example $k-1$ leaves have a common neighbour and all
their edges point away from it. How much can we save on the
$k-2$ extra vertices if the leaves are more widely distributed,
or if their edges have different orientations at a common neighbour?

Benford and Montgomery~\cite{BMmany} proved that for each
$\alpha>0$ and all sufficiently large $n$,
\[
 u(T)\le\lceil(1+\alpha)n\rceil+k,
 \qquad
 u(T)\le\lceil(1+\alpha)n\rceil\quad\text{if }\Delta(T)\le c(\alpha)n
\]
for some $c(\alpha)>0$. When $k=o(n)$, the term $\alpha n$
eventually exceeds $k$ for every fixed $\alpha>0$. To obtain
an error small compared with $k$, we apply the second bound to
trees of order $O(k)$ and treat the long paths separately.

We first consider a subtree of small maximum degree. For a real
number $z$ write $z_+=\max\{z,0\}$, and for a forest $F$ put
\[
 \exc_F(v)=(d_F(v)-2)_+,\qquad
 \exc(F)=\sum_{v\in V(F)}\exc_F(v),
\]
where $d_F(v)=0$ for $v\notin V(F)$. Summing $d_T(v)-2$ over
$V(T)$ gives $\exc(T)=k-2$. The next theorem allows us to
subtract the excess of a subtree of small maximum degree, up
to an error of $\varepsilon k$.

\begin{theorem}\label{thm:main}
For every $0<\varepsilon<1$ there exist $\delta>0$ and $k_0$ such
that the following holds. Let $T$ be an $n$-vertex oriented tree
with $k\ge k_0$ leaves. If $S$ is a nonempty subtree of $T$ with
$\Delta(S)\le\delta k$, then
\[
 u(T)\le n+\exc(T)-\exc(S)+\lfloor\varepsilon k\rfloor.
\]
\end{theorem}

If $S$ has $\ell\ge2$ leaves, then $\exc(S)=\ell-2$. These
leaves need not be leaves of $T$. Since $\varepsilon$ is arbitrary,
$\Delta(S)=o(k)$ gives $u(T)\le n+k-\ell+o(k)$ as $k\to\infty$,
uniformly in $n$.

We next consider the orientations of the leaf edges. Let $l^+(v)$ count the \emph{out-leaves} $y$ with
$v\to y$ and $l^-(v)$ the \emph{in-leaves} $y$ with $y\to v$.
For $\HH=\{v:d_T(v)>\delta k\}$ put
\[
 L_\delta=\sum_{v\in\HH}(l^+(v)+l^-(v)),\qquad
 M_\delta=\sum_{v\in\HH}\min\{l^+(v),l^-(v)\}.
\]
Thus $k-L_\delta$ counts leaves whose neighbours lie outside
$\HH$, and $M_\delta$ is the maximum number of disjoint pairs
of leaves, each consisting of an in-leaf and an out-leaf at
the same vertex of $\HH$. For $\delta k\ge4$, each $v\in\HH$
contributes at least $\delta k/2$ to $\exc(T)=k-2$, so
$|\HH|\le2/\delta$.

Up to an error of $\varepsilon k$, the next theorem saves
one extra vertex for every ten leaves with neighbours outside
$\HH$. When $n$ is large compared with $k$, it saves a further
vertex for each of the $M_\delta$ pairs.

\begin{theorem}\label{thm:strong}
For every $0<\varepsilon<1$ there are $\delta>0$, $D$ and $k_0$
such that every oriented tree $T$ of order $n$ with $k\ge k_0$
leaves satisfies
\[
    u(T)\le n+k-2-0.1(k-L_\delta)+\varepsilon k .
\]
If $n>Dk$ then
\[
    u(T)\le n+k-2-0.1(k-L_\delta)-M_\delta+\varepsilon k .
\]
\end{theorem}

We give three consequences of Theorems~\ref{thm:main} and~\ref{thm:strong}.

\begin{corollary}\label{cor:main}
Let $T$ be an oriented tree of order $n$ with $k$ leaves, and let
$\delta(\varepsilon)$ be as in Theorem~\ref{thm:main}.
For fixed $0<\varepsilon,\rho<1$ and all sufficiently large $k$,
the following assertions hold.
\begin{enumerate}
\item If $\Delta(T)\le\delta(\varepsilon)k$, then
$u(T)\le n+\lfloor\varepsilon k\rfloor$.
\item If a subtree $S$ of $T$ has at least $\rho k$ leaves and
$\Delta(S)\le\delta(\rho/2)k$, then $u(T)\le n+k-2$.
\end{enumerate}
\end{corollary}
\begin{proof}
Apply Theorem~\ref{thm:main} first with $S=T$ and then with
$\varepsilon=\rho/2$. In the latter case
$\exc(S)\ge\rho k-2\ge\lfloor\rho k/2\rfloor$ for large $k$.
\end{proof}

Thus $\Delta(T)=o(k)$ gives $u(T)=n+o(k)$ as $k\to\infty$,
uniformly in $n$.

Let $p(T)$ count the distinct neighbours of leaves. In the
example above $p(T)=2$ for $n\ge k+2$. The next corollary
deals with the other extreme, when $p(T)=k$.
\begin{corollary}\label{cor:distinct}
There is an absolute integer $p_0\ge3$ such that if the $p\ge p_0$
leaves of an oriented tree $U$ have pairwise distinct neighbours,
then $u(U)\le |U|+0.92p$.
\end{corollary}
\begin{proof}
Apply Theorem~\ref{thm:strong} with $\varepsilon=0.01$.
Each vertex has at most one leaf neighbour, so
$L_\delta\le|\HH|\le2/\delta$ for large $p$. Hence
$u(U)-|U|\le0.91p+0.2/\delta\le0.92p$.
\end{proof}

How much of the structure of the example persists near equality?
The common orientation in the next corollary may vary from one
neighbour to another.

\begin{corollary}\label{cor:near}
For every $0<\rho<1$ there exist $C_\rho$, $r_\rho$ and $k_\rho$
such that the following holds. Let $T$ be an oriented tree of
order $n\ge C_\rho k$ with $k\ge k_\rho$ leaves. If
\[
 u(T)\ge n+k-2-\rho k/20,
\]
then one can discard at most $\rho k$ of the leaves so that
the remaining original leaves have at most $r_\rho$ distinct
neighbours and, at each such neighbour, the edges to these
leaves are either all incoming or all outgoing.
\end{corollary}
\begin{proof}
Taking $\varepsilon=\rho/20$ and $C_\rho>D$ in Theorem~\ref{thm:strong}
gives $(k-L_\delta)+10M_\delta\le\rho k$. Discard all leaves with
neighbours outside $\HH$ and the smaller orientation class at
each $v\in\HH$ (either in a tie).
This removes $(k-L_\delta)+M_\delta\le\rho k$ leaves.
Since $|\HH|\le2/\delta$, we may take $r_\rho=\lceil2/\delta\rceil$.
\end{proof}

Thus if $k\to\infty$, $n/k\to\infty$ and $u(T)\ge n+k-2-o(k)$,
both $p(T)$ and $\sum_v\min\{l^+(v),l^-(v)\}$ are $o(k)$.
For each fixed $\rho$, Corollary~\ref{cor:near} eventually bounds
them by $r_\rho+\rho k$ and $\rho k$, respectively.

\subsection{Outline of the proof}
We prove Theorems~\ref{thm:main} and~\ref{thm:strong} first,
then deduce Theorem~\ref{thm:linear} using Corollary~\ref{cor:distinct}.

\emph{Reserving vertices for branches.}
We can pack many copies of a fixed rooted tree at a suitably
chosen parent. When embedding $T$, however, we do not know the
image of the parent in advance. In Section~\ref{sec:bounded} we
use the fixed point argument of Lemma~\ref{lem:comparison} and
random rounding to choose a reserve in which every outside vertex
supports almost as many copies as the best vertex inside. For
trees of order $O(k)$ this gives a saving on nontrivial branches
(Theorem~\ref{thm:pruning} and Corollary~\ref{cor:pruning}).

\emph{Joining the parts.}
If $k\ge4$ and some tournament of order $n+2$ misses $T$,
Lemma~\ref{lem:cover} covers all but $O(k)$ vertices of $T$ by
$O(k)$ disjoint directed paths whose internal vertices have degree
two. Removing the long paths leaves forests arranged in levels.
Lemma~\ref{lem:cap} handles the two end forests of order $O(k)$.
Even a constant cost per intermediate level could exceed
$\varepsilon k$, so we group levels in Section~\ref{sec:both}.

In Section~\ref{sec:paths} we first connect the prescribed ends
and then match unused vertices to the paths to make up the
shortfall on each. In particular, Corollary~\ref{cor:partition}
partitions a median order interval into directed paths joining
its first $r$ vertices to its last $r$ in any pairing. Their
prescribed orders need only exceed an absolute constant and sum
to the order of the interval.

\emph{Obtaining the exact bound.}
Suppose $n\ge Ck$ and retain one leaf at each of the $p=p(T)$
neighbours. For large $p$, Corollary~\ref{cor:distinct} embeds
the remaining tree in any tournament of order
$n-k+p+\lfloor0.92p\rfloor$. Of the $n+k-2$ available vertices,
this leaves $2(k-p)$ for reattaching the deleted leaves and at
least $0.08p-2$ for rounding. In Section~\ref{sec:round} we combine the fixed
point argument with discrepancy estimates to choose separate
reserves for in-leaves and out-leaves. The rounding cost is
less than $0.08W-2$, where
\[
 W=O\big(\sqrt{k\log(2n/k)}+\log n\big).
\]
This gives the exact bound for $p>W$ and a bound with $W$ extra
vertices in general.

In a counterexample with $k\ge4$ we have $p\le W$, so
Lemma~\ref{lem:cover} gives a directed path of order at least
$n/(10W)$ with internal vertices of degree two. Since $W/\sqrt n$
is uniformly small for large $n/k$, the path can absorb the error.
In Section~\ref{sec:last} we find a suitable set $Z$ of order
$O(\sqrt n)$ in a strong component. Shortening the path by $|Z|+W$
vertices lets us embed the central forest outside $Z$ with $W$
vertices to spare. A directed cycle through $Z$ and $W$ unused
vertices restores the path with both ends fixed.

\section{Path covers and vertex reserves}\label{sec:common}
We identify a graph with its vertex set when convenient. For
disjoint sets $A,B$, write $A\to B$ if every vertex of $A$ dominates
every vertex of $B$. Write $N^+(v),N^-(v)$ for the out- and
in-neighbourhoods. A path has length equal to its number of edges
and is \emph{bare} if its internal vertices have degree two in the
ambient forest. For $F\subseteq T$ and $r_v=d_T(v)-d_F(v)$,
\begin{equation}\label{eq:loss}
 \exc_T(v)-\exc_F(v)=\min\{r_v,\exc_T(v)\}.
\end{equation}
We use $u(T)\le 3n$~\cite{ES} and $u(T)\le n+500k$~\cite{BM}.
To complete a nonempty forest $F$ to a tree, join its components
in a chain by arbitrarily oriented edges. Use leaves for the joins, distinct for two joins in the same
component, or the sole vertex of a singleton. All affected
degrees stay at most two, so the excess is unchanged. Thus
$u(F)\le |F|+500(\exc(F)+2)$.

\subsection{A partial cover by directed paths}
Section~\ref{sec:both} uses the first bound, Section~\ref{sec:last}
the second once Lemma~\ref{lem:uniform} supplies the error bound $W$.
\begin{lemma}\label{lem:cover}
Suppose $k\ge4$ and a tournament $G$ of order at
least $n+2$ misses $T$. In $T$ there is a family of at most $8k$
disjoint directed paths covering all but at most $3000k$ vertices. Every covered
vertex has in- and out-degree one in $T$, and each path has
both external neighbours uncovered.

If $W\ge1$, $n\ge10^6k$, $|G|\ge n+k-2$, $p=p(T)\le W$ and
$u(U)\le |U|+k'-2+W$ for every oriented tree $U$ of order
$2\le |U|\le n$ with $k'\le5k$ leaves, the same family has at most $8p$ paths
and misses at most $30W$ non-leaves.
\end{lemma}
\begin{proof}
For a star take the empty family. Otherwise put $p=p(T)$ and let $a$
count the branch vertices (of degree at least three), of which $z$
are adjacent to a leaf. Deleting the leaves gives a tree with at
most $p$ leaves and at least $a-z$ branch vertices, so $a-z\le p-2$. Suppressing
degree-two vertices of $T$ gives $a-1$ edges between branch
vertices. At most $p-z$ pendant edges arise from paths with
internal vertices. Thus the number $b$ of maximal bare paths
with nonempty interior is at most $2p-3$.

A block is a maximal run of edges oriented alike along a path.
On each such bare path keep the first two and last two blocks
(all if fewer). Their nonempty interiors form our family.
Let $u_i$ count the omitted edges on path $i$. For $u_i\ge2$,
extend the omitted part by one edge at each end as in~\cite{BM}.
The resulting path of order $m_i=u_i+3$ turns at its second and
penultimate vertices. Replace it by an edge in either direction.
At each outside neighbour attach a leaf copying the edge to the
corresponding end. The outside neighbours survive since we kept
two blocks at each end.

Each replacement saves $m_i-4=u_i-1$ vertices after adding
the two leaves. Thus the new tree has order $n-D$, where
$D=\sum_i(u_i-1)_+$, and at most $k+2b\le5k$ leaves.
An embedding leaves at least $2+D$ vertices unused. When
restoring path $i$ at least $2+(m_i-4)=m_i-2$ are still free.
Take these and the images of both ends and their substitute leaves.
On these $m_i+2$ vertices Thomason's theorem~\cite[Theorem~5]{Thomason}
(see also~\cite[Theorem~2.8]{BM}) embeds the path with each end
in its prescribed pair. Indeed the first and last blocks have
length one and $m_i\ge5$ excludes the four-vertex exception.
Both choices preserve the edge to the fixed outside neighbour.
The pairs for different replacements are disjoint, so this
would restore $T$.

Thus $n+2<n-D+500(k+2b)$, and under the extra hypotheses
$n+k-2<n-D+k+2b-2+W$, so $D<W+2b$.
At most $a+8b+\sum_i u_i\le 2p+9b+D$ non-leaves are missed
(count block ends and omitted interiors). For the first bound add $k$ leaves and use $b\le2k-3$.
For the second use $b\le2p-3$ and $p\le W$.
\end{proof}

\subsection{A fixed-point lemma for reserving vertices}
We compare the worst parent outside a reserve with the best one inside.

\begin{lemma}\label{lem:comparison}
Let $V$ be a finite set and $0\le t\le |V|$. Put
$P_t=\{p\in[0,1]^V:\sum_v p_v=t\}$. For any continuous map
$F:P_t\to\mathbb R^V$ there exists $p\in P_t$ such that
\[
 F_v(p)\le F_x(p) \quad\text{whenever } p_v>0\text{ and }p_x<1 .
\]
In particular, let $\varnothing\ne U\subseteq V$ contain every
$v$ with $p_v=1$ and no $v$ with $p_v=0$. If
$|f_v(U)-F_v(p)|\le e$ for every $v\in V$, then
\begin{equation}\label{eq:comparison}
 f_x(U)\ge\max_{v\in U} f_v(U)-2e\quad (x\notin U).
\end{equation}
\end{lemma}
\begin{proof}
The set $P_t$ is nonempty, compact and convex. Let $\pi$ denote
Euclidean projection onto it. By Brouwer's fixed point theorem
the continuous map $p\mapsto\pi(p-F(p))$ has a fixed point $p$.
The projection inequality gives
$\langle F(p),z-p\rangle\ge0$ for every $z\in P_t$. Moving a
small positive amount from $v$ to $x$ gives the first assertion.
For $v\in U$ and $x\notin U$ the two coordinate conditions hold,
so the two errors together give \eqref{eq:comparison}.
\end{proof}

\section{Repeated branches}\label{sec:bounded}
Let $H$ be a fixed rooted oriented tree of order $b$ with $a$
vertices without children. Attach its root $v$ to a parent $x$
by a prescribed edge. Copies at $x$ are disjoint except for $x$.
For $b>1$ we aim to use at most $0.9$ extra vertices per leaf.
We first choose $x$ freely and then use \eqref{eq:comparison}
to obtain the same saving when $x$ is specified later.

\subsection{Packing at a common parent}
\begin{lemma}\label{lem:packing}
Put $c_H=2$ for $b=1$ and $c_H=b+0.9a$ otherwise. Every
tournament of order $N$ admits at least $N/c_H-o(N)$ copies
of $H$ at some parent, uniformly over the tournaments. More
precisely, if $b\ge3$, then for all sufficiently large $N$ some
parent admits at least $N/(b+c)$ copies, where $c=0.9$ if $v$ is a source
or sink in $H$, and $c=1.8$ otherwise.
\end{lemma}
\begin{proof}
Reverse all edges if necessary so $x\to v$. Write
$A=N^+(x), B=N^-(x)$, initially taking $x$ of maximum
out-degree. Averaging settles $b=1$.

\step{Two new vertices}
For $b=2$ we in fact obtain $q$ copies if
$N\ge\lceil8q/3\rceil+3$. Match $A$ to $B$ using edges in the
direction of the second edge, then pair off unused vertices of
$A$ in any order. If a maximum matching leaves
$u$ vertices of $B$ unmatched, this gives $\lfloor(N-1-u)/2\rfloor$
copies. Failure implies $u\ge N-2q>N/4$. By Hall's theorem~\cite{Hall},
$u=\max_{Y\subseteq B}(|Y|-|N(Y)|)$ in the bipartite graph,
since this is the least number of universal vertices we must add
on the $A$ side to saturate $B$. With $Y$ maximising and
$D=A\setminus N(Y)$ we have $|D|+|Y|=|A|+u$ and no eligible
edges between them. Both sizes are at least $u$ since $|B|\le|A|$.
If $Y\to D$, averaging out-degrees in $Y$ yields
$|D|+1+(|Y|-1)/2\le|A|$, forcing $|Y|\ge2u+1>N/2$.
If $D\to Y$, none of these edges is eligible, so the matching
requires edges from $B$ to $A$. Now $|Y|+(|D|-1)/2\le|A|$
gives $|D|\ge2u-1$. As the new parent take a vertex $z$ of
maximum out-degree in $D$. Reserve $u-1$ out-neighbours
there and pair $u-1$ other vertices $w\ne z$ of $D$ with distinct
$y\in Y$ to give $z\to y\leftarrow w$. Pairing the reserve gives
$\lfloor3(u-1)/2\rfloor\ge q$ copies in total. As $8/3<2.9$,
this proves the claim for $b=2$.

\step{Packing for a fixed parent when $b\ge3$}
For each $x$ put $A=N^+(x)$ and $B=N^-(x)$. Group the components
of $H-v$ by the direction of their edge to $v$, with total orders
$t\ge s$. Call the larger group's direction \emph{primary},
choosing outward in a tie. Put one group in $B$ and the rest
of $H$ in $A$. The crossing edges all meet $v$ and point from
$A$ to $B$ for the outward group and from $B$ to $A$ for the inward
group. The ratio of vertices used in $B$ to those in $A$ is
$p=t/(s+1)$ for the primary group and $q=s/(t+1)$ for the other.

Fix $0<\eta<1/10$. Partition $A,B$ so that at most $\eta N^2$
cross pairs of vertices lie in irregular class pairs~\cite{Sz}.
A pair $(X,Y)$ is irregular if restricting each class to a subset
of relative size at least $\eta$ can change the density from $X$
to $Y$ by more than $\eta$. Start with one class per nonempty
side. In each failed round choose one witnessing rectangle per
irregular pair and refine by the chosen subsets. Each class splits
into at most $2^r$ parts if the other side has $r$ classes.
Each witness has relative size at least $\eta^2$ and density
deviation greater than $\eta$. By variance the sum of squared
densities weighted by pair sizes rises by at least $\eta^5N^2$
per round. It is at most $N^2$, giving a class bound in terms of $\eta$.

On regular pairs allow each direction of density at least $2\eta$,
and elsewhere neither. At most $3\eta N^2$ edges are disallowed.
Let $\eta\to0$ so slowly that there are $o(\sqrt N)$ classes
uniformly in $x$ and $\eta^2\sqrt N\ge3b$.

First pack fractional copies on allowed primary pairs, giving
each class capacity equal to its order. For a union $U$ of
$B$-classes let $D_x(U)$ be the union of their neighbours among
the $A$-classes in these pairs. At least $|U|-p|D_x(U)|$ units of
$U$ must remain uncovered. We attain the maximum of these bounds,
$M_x=\max_U(|U|-p|D_x(U)|)$, allowing $U=\varnothing$.

Indeed, clone each $A$-vertex $t$ times and each $B$-vertex $s+1$
times and match across allowed primary pairs. A set of $B$-clones
of maximum deficiency may be taken to be a union of whole classes,
since adding twins preserves its neighbourhood. Hall's formula
leaves $(s+1)M_x$ unmatched $B$-clones. Each match represents
$1/(t(s+1))$ of a copy, using $1/t$ in $A$ and $1/(s+1)$ in $B$.
This leaves capacities $A'=|A|-(|B|-M_x)/p$ and $M_x$, respectively.

If $s>0$, pack maximally in the other direction. The unused
capacity in $B$ minus $q$ times that in $A$ stays equal to
$M_x-qA'$. Class pairs with capacity left on both sides admit
neither direction by maximality of both packings. They are
irregular, so the product of the total unused capacities in
$A$ and $B$ is at most $\eta N^2$. One is at most $\sqrt\eta N$.
Since $q\le1$, at most $[M_x-qA']_++\sqrt\eta N$ remains in $B$.
For $s=0$ we simply leave $M_x$. Thus we can leave in $B$ at most
\begin{equation}\label{eq:left}
 \big[(1-q/p)M_x+q(|B|/p-|A|)\big]_++o(N)
\end{equation}
vertices, while covering all but $o(N)$ of $A$.

To realise the packing, discard pairs touching classes smaller
than $\sqrt N$, scale by $1-2\eta$ and round down per pair and
direction. The class count and fixed copy sizes give a loss of
$o(N)$. At least a $2\eta$ fraction of each class remains at
each step. Regularity gives density at least $\eta$ in the required
direction, so at least an $\eta/2$ fraction on the $A$ side see at least
an $\eta/2$ fraction on the $B$ side. Both sets have size at least
$3b$. Embed the part containing $v$ in the former, then the other
components among the neighbours of its image, using the $3n$ bound
on disjoint sets. Fill $A$ with whole copies down to fewer than $3b$
remaining vertices.

\step{Choosing the parent}
Here $c=0.9$ for $s=0$ and $c=1.8$ otherwise. Each nonempty
group contains a vertex without children, so $c\le0.9a$.
Suppose that along a sequence $N\to\infty$ no parent admits
at least $N/(b+c)$ copies. At least $N-1-bN/(b+c)=hN-1$ vertices remain
uncovered, where $h=c/(b+c)$. Thus \eqref{eq:left} is at least
$hN-o(N)$ for every $x$.

First suppose the primary direction is outward. Choose $x$ of
maximum out-degree. All but at most $3\eta N^2$ edges between
$U$ and $A\setminus D_x(U)$ point towards $A$. For
$|U|\ge\sqrt\eta N$, averaging out-degrees in $U$ gives
\[
 |A|\ge(|U|-1)/2+1+|A|-|D_x(U)|-3\sqrt\eta N.
\]
Thus $|D_x(U)|\ge |U|/2-o(N)$ for all $U$, including the smaller
sets, and $M_x\le(1-p/2)_+|B|+o(N)$. If $p\ge2$, then
\eqref{eq:left} gives $h\le0$. Otherwise $s>0$ and $|A|\ge |B|$
gives
\[
 h\le \tfrac12[1-(p+q)/2]_+\le1/(b+1)
\]
since $p+q+2=b/(s+1)+b/(t+1)\ge4b/(b+1)$. Both are impossible.

Now suppose the primary direction is inward. Then $t>s$ and
$p\ge1$. For each $x$ choose $U_x$ attaining $M_x$ and put
$u_x=|U_x|/N$ and $c_x=|D_x(U_x)|/N$. Since $h>0$ and
$|A|+|B|=N-1$, the bound on \eqref{eq:left} gives
\[
 (1-q/p)(u_x-pc_x)\ge h+q-q(1+1/p)|B|/N-o(1).
\]
Whenever $q(1+1/p)|B|/N\ge h+q$, replace $U_x$ by
$\varnothing$. This sets $u_x=c_x=0$ and preserves the inequality.
Let $R$ and $C$ be the averages of $u_x$ and $c_x$ over all vertices.
For this one choice of the sets $U_x$ we claim both inequalities
\begin{equation}\label{eq:pair}
 h+\tfrac q2(1-1/p)\le(1-q/p)(R-pC)+o(1),\qquad
 R^2/2\le N^{-1}\sum_x u_xc_x+o(1).
\end{equation}
The first follows by averaging, since $|B|=d^-(x)$ has mean
$(N-1)/2$. For the second put $r_y=|\{x:y\in U_x\}|$,
so $\sum_y r_y=RN^2$. Each pair $x\to x'$ counted in
$\binom{r_y}2$ has $x'\in N^+(x)\cap N^+(y)$ since
$y\in U_{x'}\subseteq N^-(x')$. For fixed $x$, apart from at most
$3\eta N^2$ disallowed edges $y\to x'$, we have $x'\in D_x(U_x)$.
Thus Cauchy--Schwarz and this count give
\[
 R^2N^3/2-O(N^2)\le\sum_y\binom{r_y}2
 \le N^2\sum_x u_xc_x+o(N^3).
\]

For $s\ge2$, either $u_x=0$ or
$u_x\le |B|/N<\lambda=p(1+h/q)/(p+1)$ by our choice of $U_x$.
Hence $R^2/2\le\lambda C+o(1)$ and
$R-pC\le R-pR^2/(2\lambda)+o(1)\le\lambda/(2p)+o(1)$.
Substituting in \eqref{eq:pair} and taking limits gives
\[
 0\ge h+\tfrac q2(1-1/p)-\frac{(1-q/p)(1+h/q)}{2(p+1)}
 =\frac{bh}{2(t+1)}(1-1/s+1/t-1/c).
\]
This fails for $s\ge3$ and for $s=2$, $t<18$.

For the remaining cases use $u_x\le1-c_x$ in \eqref{eq:pair}.
Averaging $c_x-c_x^2$ gives $R^2/2\le C-C^2+o(1)$.
Maximising $\sqrt{2C(1-C)}-pC$ at $C=(1-p/\sqrt{p^2+2})/2$ gives
\[
 h\le \frac{1-q/p}{\sqrt{p^2+2}+p}-\tfrac q2(1-1/p).
\]
For $s=0$ this forces $c\le(t+1)/(\sqrt{t^2+2}+t-1)<0.9$
(check $t=2$, then use $(t+1)/(2t-1)$).
For $s=1$ the right side is below $1/t$ for $t\ge5$, and below
$0.245,0.20,0.16$ for $t=2,3,4$, respectively, always below
$1.8/(t+3.8)$. For $s=2$, $t\ge18$ it is at most
$3/(2t)-(1-3/t)/(t+1)<1/t<1.8/(t+4.8)$.
\end{proof}

\subsection{Pruning the tree}
Lemma~\ref{lem:comparison} turns the packing of Lemma~\ref{lem:packing}
into a set that works for every parent outside it.

\begin{lemma}\label{lem:branches}
Fix $H$ as above, $D'>0$ and $\eta>0$. For all sufficiently large
$k$ and each integer $q\ge0$, every tournament $G$ of order
$c_Hq+\eta k\le N\le D'k$ has a set $U$ of at most $c_Hq+\eta k$
vertices such that, for every $x\notin U$, there are $q$ disjoint
copies of $H$ in $U$ attached to $x$ in the prescribed direction.
\end{lemma}
\begin{proof}
Let $f_x(U)$ be the maximum number of such copies in
$U\setminus\{x\}$. In Lemma~\ref{lem:comparison} take
$t=c_Hq+\eta k/2$ and $F_x(p)=\mathbb E f_x(U)$, including
each $v$ independently with probability $p_v$. These functions
are polynomials, and changing one inclusion changes each count
by at most one. At the resulting point $p$, McDiarmid's
inequality~\cite{McD} and a union bound give errors at most
$k^{2/3}$ in all counts and the size simultaneously, except with
probability at most $2(N+1)e^{-2k^{4/3}/N}=o(1)$.
Fix such a rounding. It preserves integral coordinates and gives
$|U|=t+O(k^{2/3})$. By Lemma~\ref{lem:packing} in $G[U]$ and
\eqref{eq:comparison}, for every $x\notin U$ we have
\[
 f_x(U)\ge |U|/c_H-o(k)-2k^{2/3}
          =q+\eta k/(2c_H)-o(k)\ge q .
\]
Also $|U|\le c_Hq+\eta k$, as required.
\end{proof}

\begin{theorem}\label{thm:pruning}
For every $D\ge1$ and $0<\gamma<1$ there are $\delta>0$ and
$k_0$ such that the following holds for all $k\ge k_0$.
Let $Q$ be an oriented tree of order at most $Dk$ and let $L$
be a nonempty subtree with $\Delta(L)\le\delta k$. Among the $h$
leaves of $Q$ outside $L$, let $h_0$ have a neighbour of degree
greater than $\delta k$ in $Q$. Then
\[
 u(Q)\le |Q|+\lfloor 0.9h+0.1h_0+\gamma k\rfloor .
\]
\end{theorem}
\begin{proof}
For some $d>0$, every tree of order $m\le Dk$ and maximum degree
at most $dk$ embeds on $m+\lfloor\gamma k/2\rfloor$ vertices.
For $m<\gamma k/8$ use $3m$. Otherwise put $\alpha=\gamma/(4D)$
and $d=c(\alpha)\gamma/8$. Since $dk\le c(\alpha)m$ and
$\alpha m\le\gamma k/4$, the claim follows for large $k$
from Benford and Montgomery~\cite[Theorem~1.2]{BMmany}.

Put $\delta=d/3$ and root $Q$ in $L$. Add to $L$ all vertices
whose descendant subtrees have order greater than
$M=\lceil3D/d\rceil$, then all remaining components whose parent
has degree at most $dk$ in $Q$. The resulting subtree $L'$ has
maximum degree at most $dk$. Indeed, a vertex of degree greater than $dk$
in $Q$ cannot lie in an added small component. In $L'$ it has
at most one parent, at most $\delta k$ children in $L$ and at most
$Dk/M$ other children, since the latter have disjoint descendant subtrees of
order greater than $M$.

Group the omitted branches by parent, rooted type and attachment
direction. There are at most $J=J(D,\gamma)$ groups, since each
branch has order at most $M$ and fewer than $2D/d$ parents occur.
Apply Lemma~\ref{lem:branches} successively with $D'=3D+2$ and
$\eta=\gamma/(4J)$. A singleton branch contributes a leaf counted
by $h_0$. In all other branches, vertices without children are
leaves of $Q$ outside $L$. Thus the reservations use at most
$|Q|-|L'|+0.9h+0.1h_0+\gamma k/4$ vertices. From the stated
host order this leaves at least $|L'|+3\gamma k/4-1$ vertices.
Embed $L'$ there. Each parent is outside its group's reserve,
so all groups can now be attached independently. Finitely many
types and directions suffice, giving uniform constants.
\end{proof}

\begin{corollary}\label{cor:pruning}
For every $D\ge1$ and $0<\rho<1$ there exist $\delta>0$ and
$k_0$ such that the following holds. If an oriented tree $Q$ of
order at most $Dk$ with $k\ge k_0$ leaves has a subtree $L$ of
maximum degree at most $\delta k$ containing at least $\rho k$
of the leaves of $Q$, then
$u(Q)\le |Q|+\lfloor(1-\rho/2)k\rfloor$.
\end{corollary}
\begin{proof}
Take $\gamma=\rho/2$ in Theorem~\ref{thm:pruning} and use
$h_0\le h\le(1-\rho)k$.
\end{proof}

For the two end forests in Section~\ref{sec:both} we need the following form.

\begin{lemma}\label{lem:cap}
Fix $D\ge1$, $0<\gamma<1$. There is a $\delta>0$ such that
for large $k$, any nonempty subtree $S$ of $T$ with
$\Delta(S)\le\delta k$ and any nonempty induced forest $F$ of $T$
of order at most $Dk$ satisfy
\[
 u(F)\le |F|+\left\lfloor\min\left\{
 \sum_{v\in F}(\exc_T(v)-\exc_S(v)),\,
 0.9(\exc(F)+2)+0.1P(F)\right\}+\gamma k\right\rfloor ,
\]
where $P(F)$ counts leaves adjacent in $F$ to vertices of degree
greater than $\delta k$ in $F$.
\end{lemma}
\begin{proof}
Take $\delta$ from Theorem~\ref{thm:pruning} for $D,\gamma$.
The singleton case is immediate, so assume $|F|\ge2$ and $\delta k>2$. In each component $K$
choose a subtree $L_K$ containing $K\cap S$ with all its leaves
in the leaf set of $K$. If $|K\cap S|\ge2$, extend each leaf of
the connected intersection out to a leaf of $K$ if necessary.
The extensions are disjoint since $T$ is a tree. For $|K\cap S|\le1$ take
a leaf-to-leaf path in $K$ containing $K\cap S$, or $K$ for a singleton.

Chain the components through leaves of the $L_K$, using singletons
directly, to obtain a tree $Q$ and a joined subtree $L$. Then
$\Delta(L)\le\max\{2,\Delta(S)\}$ and $h=\exc(Q)-\exc(L)$,
since the leaves of $L$ are exactly the leaves of $Q$ in $L$.
Also $h_0\le P(F)$, as joins affect only vertices of final degree
at most two. For $v\in F$,
\[
 \exc_Q(v)-\exc_L(v)\le \exc_F(v)-\exc_{F\cap S}(v)
 \le\exc_T(v)-\exc_S(v).
\]
Indeed every edge lost from $S$ at $v$ is lost from $T$ there,
so \eqref{eq:loss} applies. Apply Theorem~\ref{thm:pruning}
to $Q,L$ and use $h_0\le h$ for the first estimate
and $h\le\exc(F)+2$ for the second.
\end{proof}

\section{Directed paths of prescribed lengths}\label{sec:paths}
Joining prescribed pairs one at a time may leave vertices that
cannot be put on the last path. We construct all paths at once,
allowing small trees at the junctions.

A \emph{median order} maximises the number of forward edges of
a tournament~\cite{HTmedian}. Each interval inherits this property.
Moving its first vertex to the end shows that it dominates at least
half the others, and dually for the last vertex. Thus consecutive
vertices form a directed path.

Call positions in the order \emph{indices}. To a set $Y$ of
indices at pairwise distance at least $D$ add $r$ arbitrary
indices. In an interval of width $g$ (the difference of its ends),
the number of indices at distance less than an integer $1\le d\le D$
from the resulting set is at most
\begin{equation}\label{eq:spacing}
 2d(g/D+3+r).
\end{equation}
Indeed enlarge the interval by $d$ on both sides and count $Y$.
We need the following spaced version of the short paths
in~\cite[Lemma~2.9]{BM}.

\begin{lemma}\label{lem:jump}
For indices $x<y$ with $g=y-x\ge1000d$, $d\ge5$ integral,
forbid at most $g/50$ intervening indices. There is a directed
path of length three (a \emph{jump}) from $x$ to $y$ with two
allowed intervening indices at distance at least $d$.
\end{lemma}
\begin{proof}
Let $U,V$ be $N^+(x),N^-(y)$ restricted to allowed intervening
indices. If $|U\cap V|>d$ use its extremes in their edge direction.
Otherwise colour $U\setminus V$ red, $V\setminus U$ blue and
the rest grey. The interval property gives
$|U|,|V|\ge g/2-1-g/50$, allowing for the other endpoint.
Subtracting $2|U\cap V|$ from their combined size shows there
are at most $0.04g+2d+1$ grey positions. By the interval property the first
$\lfloor(g-1)/2\rfloor$ positions contain at least $0.23g-d-1$
reds, and the last as many blues. If no red dominates a blue at
distance at least $d$, stably move all blues before the reds, fixing
grey positions. Each reversed red-blue pair gains one forward
edge except possibly $dg$ close pairs. Even allowing for all grey
incidences the gain is at least
$(0.23g-d-1)^2-2dg-(0.04g+2d+1)g>0$, a contradiction.
\end{proof}

\step{Corrected orders}
Delete indices of mutual spacing at least $D\ge100$, avoiding
the first and last two. At each deletion $i$ swap its neighbours
if their edge points backwards. In that case $i+1$ has at least
two in-neighbours among its three predecessors and $i-1$ has at
least two out-neighbours among its three successors. Thus
$i-2,i+1,i-1,i+2$ form a directed path, as does the corrected
order. Call its positions \emph{ranks}. After each round correct
the original order using all deletions to date. Earlier swaps
persist as long as the union has spacing at least $100$.

Each survivor moves at most one place among survivors. Hence a
rank gap $g\ge10$ gives the same index order, with gap $h$ satisfying
\begin{equation}\label{eq:ranks}
 g-2\le h\le(g+3)/(1-1/D).
\end{equation}
Indeed at most $h/D+1$ deletions intervene. At most four intervening
survivors lie outside the open rank interval. For $g<10$ the
absolute index gap is at most $13$.

\step{Counting neighbours in a window}
Among the preceding $g$ ranks a vertex has at least $0.48g-6$
in-neighbours. For $g\ge10$ the original interval gives at least
$h/2-h/D-5$ even if a swap crosses a boundary. For $g<10$ the
bound is trivial. Thus if we skip the nearest $a$ ranks and
take the next $b$, the number of in-neighbours on the left,
or out-neighbours on the right, is at least
\begin{equation}\label{eq:window}
 0.48(a+b)-6-a=0.48b-0.52a-6.
\end{equation}
This also holds for windows in the original order.

\subsection{Embedding a forest with prescribed connections}
\begin{lemma}\label{lem:guard}
Let $m\ge1$ and $r,s\ge0$ be integers. In an interval of the
corrected order with $D\ge10^{13}$ and
size at least $m+s+10^9(r+\log_2(m+2))$, we can embed any forest
$F$ with $u(F)\le m$ and leave $s$ vertices free. For two lists
of at most $r$ vertices of $F$ each, allowing repetitions, we
can simultaneously join the first ranks to the first list and
the second list to the last ranks by directed paths of length
seven. Use one rank per entry, counting inwards from either end.
Call these ranks \emph{leaders}. The paths meet $F$ only at
their attachments and are disjoint except for shared attachments.
\end{lemma}
\begin{proof}
For either sign, an $N$-vertex tournament has an $h$-set $U$,
$h<N$, giving each outside vertex at least $h/3-\log_2 N$
neighbours of that sign in $U$. Start with $U=\varnothing$.
Give each outside vertex weight $w_x=2^{-|N^\pm(x)\cap U|}$
and let $W=\sum_x w_x$. Adding a vertex with probability
proportional to its weight decreases $W$ in expectation by
\[
 \frac{\sum_x w_x^2+\tfrac12\sum_{\{x,y\}}w_xw_y}{W}\ge W/4.
\]
Indeed the chosen vertex disappears and exactly one orientation
of each pair contributes a halving. Choose at least this decrease
at every step. Then $w_x\le N(3/4)^h\le N2^{-h/3}$, as required.

Put $d=r+\lceil\log_2(m+2)\rceil$, $h=64d$, $L=1000h$.
Working inwards from the leaders at each end, skip $L$ ranks,
take $h$ intermediate vertices and skip another $L$. A central
block of $m+6h$ ranks fits since $4L+8h+2r$ is below the allowed
overhead. In it choose disjoint $h$-sets successively, one per
sign. Each remaining vertex has at least $2r$ neighbours of each
sign in the corresponding set since $m+6h\le2^{d+9}$.

Pair each set bijectively with the intermediate vertices on its
side, negative on the left and positive on the right. Join each
pair by a forward jump. At least $m$ central vertices remain free.
Embed $F$ there. For all entries choose distinct neighbours of the
required signs in the sets and join the paired intermediate vertices
to the leaders by forward jumps outside the block.

For each jump choose interiors strictly between its ends in rank.
The two sets, intermediate vertices, leaders and earlier interiors
forbid at most $14h$ ranks. For index gap $g\ge L-2$, deletions
and boundary exceptions exclude at most $g/D+5$ more. The total
is below $g/50$, so Lemma~\ref{lem:jump} applies with spacing five.
Two jumps and one edge give length seven. Discarding unused paths
leaves at most $|F|+14r$ vertices occupied.
\end{proof}

\subsection{Joining consecutive levels}
Consider a sequence of light and heavy levels, with both extremes
heavy. Each consecutive pair is joined by one or more directed
paths (\emph{links}) from the earlier to the later level. Links
may share attachments but have disjoint interiors off the levels.
Each incidence specifies an attachment vertex. At heavy levels
distinct attachment vertices have distinct prescribed images.
At each light level the \emph{pieces} are disjoint oriented trees
of order at most $B$, where $B\ge1$ is an integer. Every piece
meets a link and some piece at each light level meets both an
incoming and an outgoing link.

Delete a set $Z$ of indices of spacing at least $10^{13}$ from
a median order as above. Allocate a rank interval (a \emph{strip})
to each consecutive pair in level order, avoiding previously
embedded vertices. Link $i$ requires $p_i\ge10^{33}B$ interior
vertices.
\begin{itemize}
\item At each heavy end order the incident links independently.
The first, called distinguished, has the required edge to or from
the nearest strip vertex. For any other link put
$a=10^{-8}\sum p_i$ over its predecessors at this end. Its
attachment is on this side with at most $a$ intervening ranks
(before the strip at a left end, after it at a right end), or
in $Z$ within index distance $a$ of this end on either side.
\item At each light level make one choice for both adjacent strips.
Distinguish a piece and two of its links, one entering at $y$
and one leaving at $x$.
Assign each other piece to the left strip if it has an incoming
link and to the right otherwise. If the path from $y$ to $x$ is
directed (including $y=x$), give it consecutive ranks abutting both
strips. Assign remaining components sending an edge to this path
to the left, the others to the right. Otherwise cut a backward edge
$u\to v$ with $u$ on the $x$-side, assigning the $x$-component
left and the $y$-component right. Here the strips abut directly.
\end{itemize}
A strip assigned $f$ piece vertices has order $\sum_i p_i+f$,
summing over its links. Paths $y,\ldots,x$ between strips have
separate ranks. All allocations are disjoint.

\begin{lemma}\label{lem:links}
Under these assumptions we can embed all pieces and realise
all links with their prescribed ends and lengths, using every
allocated rank exactly once.
\end{lemma}

With two levels, neither the number of paths nor the ratios of
their orders need be bounded.

\begin{samepage}
\begin{corollary}\label{cor:partition}
Let $v_1,\ldots,v_m$ be an interval in a median order of a
tournament or in the corrected order after deleting indices at
mutual distance at least $10^{13}$, avoiding the first two and
last two indices. Let $r\ge1$ and let $m_1,\ldots,m_r$
be integers with $m_i\ge10^{33}+2$ and $\sum_{i=1}^r m_i=m$.
For every permutation $\pi$ of $\{1,\ldots,r\}$, the interval
can be partitioned into directed paths $P_1,\ldots,P_r$ such
that $P_i$ has order $m_i$ and runs from $v_i$ to
$v_{m-r+\pi(i)}$.
\end{corollary}
\begin{proof}
Take two heavy levels, $B=1$, the strip $v_{r+1},\ldots,v_{m-r}$
and $p_i=m_i-2$. At each end order the links by increasing
distance of the attachment from the strip. The distinguished
edges exist because consecutive ranks form a directed path.
The $j$th attachment has $j-1$ intervening ranks, whereas for
$j\ge2$ the allowed number is at least $10^{25}(j-1)$.
Thus Lemma~\ref{lem:links} applies.
\end{proof}
\end{samepage}

\begin{proof}[Proof of Lemma~\ref{lem:links}]
First embed the pieces and cross boundaries as in
Figure~\ref{fig:strip}(a). In each strip build the links on both
sides of a middle interval. Once the deficits are known, use a
matching and the witnesses in Figure~\ref{fig:strip}(b) to fill them.

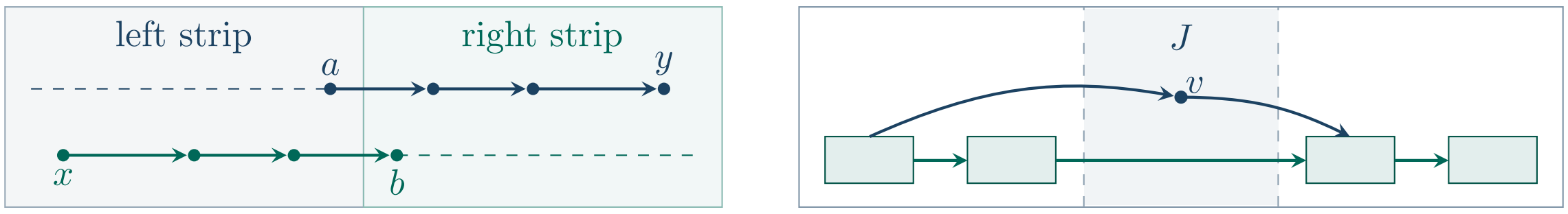
\begin{figure}[htbp]
\centering
\begin{tikzpicture}[x=1cm,y=1cm,>=stealth,font=\small]
\definecolor{ink}{RGB}{28,66,98}
\definecolor{pine}{RGB}{0,104,88}
\draw[fill=ink!5,draw=ink!45] (0,0) rectangle (3.45,1.93);
\draw[fill=pine!5,draw=pine!45] (3.45,0) rectangle (6.90,1.93);
\node[ink] at (1.72,1.64) {left strip};
\node[pine] at (5.17,1.64) {right strip};
\draw[ink,dashed] (.25,1.14)--(3.13,1.14);
\draw[pine,dashed] (3.77,.50)--(6.65,.50);
\foreach \a/\b in {3.13/4.12,4.12/5.08,5.08/6.34}
  \draw[ink,thick,->,shorten >=2pt] (\a,1.14)--(\b,1.14);
\foreach \a/\b in {.56/1.82,1.82/2.78,2.78/3.77}
  \draw[pine,thick,->,shorten >=2pt] (\a,.5)--(\b,.5);
\foreach \a in {3.13,4.12,5.08,6.34} \fill[ink] (\a,1.14) circle (1.7pt);
\foreach \a in {.56,1.82,2.78,3.77} \fill[pine] (\a,.5) circle (1.7pt);
\node[above,ink] at (3.13,1.14) {$a$};
\node[above,ink] at (6.34,1.14) {$y$};
\node[below,pine] at (.56,.5) {$x$};
\node[below,pine] at (3.77,.5) {$b$};
\node at (3.45,-.35) {(a) Two distinguished links};
\begin{scope}[xshift=7.64cm]
\draw[draw=ink!55] (0,0) rectangle (7.35,1.93);
\fill[ink!6] (2.74,.02) rectangle (4.61,1.91);
\draw[ink!50,dashed] (2.74,0)--(2.74,1.93) (4.61,0)--(4.61,1.93);
\foreach \a in {.25,1.62,4.88,6.25} {
 \draw[pine!80!black,fill=pine!11] (\a,.23) rectangle +(0.85,.45);}
\draw[pine,thick,->] (1.10,.45)--(1.62,.45);
\draw[pine,thick,->] (2.47,.45)--(4.88,.45);
\draw[pine,thick,->] (5.73,.45)--(6.25,.45);
\node[ink] at (3.675,1.64) {$J$};
\fill[ink] (3.675,1.06) circle (1.8pt);
\node[ink,above right,inner sep=1pt] at (3.675,1.06) {$v$};
\draw[ink,->,thick,shorten >=2pt] (0.68,.68) to[bend left=17] (3.675,1.06);
\draw[ink,->,thick] (3.675,1.06) to[bend left=13] (5.3,.68);
\node at (3.675,-.35) {(b) Two witnesses on one link};
\end{scope}
\end{tikzpicture}
\caption{In (a) the links through the adjacent ends $a,b$ exchange two
vertices each. In (b) a vertex $v$ of the middle interval $J$ has
an in-neighbour and a later out-neighbour on one link. These
witnesses allow $v$ to be inserted without changing the ends.}
\label{fig:strip}
\end{figure}

\step{Light levels}
Put $H=10^{21}B$, $A=5\cdot10^{11}$, $S=10^8$.
List pieces with incoming links and those with outgoing links
separately. Start both lists with the common pieces in the same
order, distinguished piece first. Order the links accordingly,
distinguished link first. Thus link $j$ meets a piece numbered
at most $j$ in its list. For each part of piece $i$ assigned to
a strip use the window $[(i-1)H+H/100,iH-H/100]$ there, counting
ranks from the boundary starting at one. With $q$ links an end
uses at most $qH$ of at least $10^{33}Bq$ ranks.

Here and in Section~\ref{sec:both}, to embed a tree $U$ with
prescribed spacing we greedily choose $3|U|$ candidates and apply
the $3n$ bound. We count temporary choices in \eqref{eq:spacing}.

Within strips keep piece vertices at index distance at least $A$
from one another and from $Z$. By \eqref{eq:ranks} the windows
have index span at most $1.01H$ and separation greater than $A$.
Any $0.11H$ candidates in one window suffice, since allowing
$B$ earlier and $3B$ temporary choices excludes at most
$2A(1.01H/10^{13}+3+4B)<0.11H$ indices by \eqref{eq:spacing}.
This places the undistinguished pieces. At a directed boundary
use the corrected path through $y,\ldots,x$ and its two adjacent
edges. For each attached component the first window has at least
$0.98H$ ranks after a gap of at most $H/100+B$, giving over
$0.45H$ candidates of the required sign by \eqref{eq:window}.

For a backward edge take $d=0.97H$ consecutive indices on each
side, starting three indices beyond the near end of each first
window and going away from the boundary. Survivors are in the
windows by the one-place displacement. At most $0.03H$ indices
intervene by \eqref{eq:ranks}. More than $0.46d^2$ edges go
left to right, for otherwise swapping the two blocks gains at
least $0.08d^2-2d(0.03H)>0$ forward edges. Thus at least $d/4$
left vertices each dominate at least $d/5$ on the right.
Both $d/4$ and $d/5$ exceed $0.11H$. Embed the $x$-component
among the former, then the $y$-component among the out-neighbours
of the image of $u$ on the right, with the same exclusions.

\step{Crossing a backward edge}
Let $a,b$ be the last left and first right strip vertices.
Jump from $a$ to $y$ with two interior vertices in the right strip and
from $x$ to $b$ with two in the left. Call these jumps special.
Keep all jump interiors at spacing $S$, also from $Z$ and strip
pieces. For an index gap $g\ge10^{16}-2$, excluding $Z$, strip
pieces and up to four earlier special interiors in the strip costs
\begin{equation}\label{eq:special}
 2S(g/A+7)<g/2000
\end{equation}
by \eqref{eq:spacing}. Special gaps are at least $H/100-2$.
At most four intervening survivors are outside the required strip.
Avoid its first and last $2S$ ranks as well to separate strips.
Since $g/2000+4+4S<g/50$, Lemma~\ref{lem:jump} applies.

Delete strip pieces and special interiors and correct again.
New swaps miss the strip ends, so $a,b$ stay fixed. At each
backward boundary each strip supplies two interior vertices for
the other strip's distinguished link. Deduct two from $p_i$ at
each such end where link $i$ is distinguished, leaving $a_i\ge p_i-4$.
For a strip with $r$ backward boundaries the reduced order is
\[
 \left(\sum_i p_i+f\right)-f-2r=\sum_i a_i.
\]
For the $j$th link at either end, $j\ge2$, let $P$ be the sum
of the preceding $a_i$. Its attachment is within index distance
$2\cdot10^{-8}P$ of the strip end. Use \eqref{eq:ranks} and
the heavy end condition, or the light end window bound
$1.01(jH+B)+10$ and $j\le2(j-1)$.

\step{Allocating intervals}
Put $M=10^{16}$. Give link $i$ exactly
$w_i=\lfloor a_i/(10^4M)\rfloor$ labels and put $Q=\sum_i w_i$.
As $w_i\ge10^{12}$, we have $10000Mw_i\le a_i\le10001Mw_i$.
Cut $4500Q$ intervals of order $M$ (\emph{cells}) from each end,
leaving a middle interval $J$ of order between $1000MQ$ and
$1001MQ$. At either end give each label one of the outermost $Q$
cells, grouped by link in the prescribed order, for the end
connections. The other cells will let us insert vertices of $J$.

For $v\in J$ a left cell is good if it contains at least $M/10$
in-neighbours of $v$, a right cell if it contains as many
out-neighbours. On either side the $4499Q$ unassigned cells
form a window of $4499MQ$ ranks at a gap of at most $|J|$.
By \eqref{eq:window} it contains at least
$0.48(4499MQ)-0.52|J|-6>1100MQ$ neighbours of the required sign.
At least $700Q$ cells are good, as otherwise there are at most
$(700+3799/10)MQ$ such neighbours.

To match unused vertices of $J$ to links we need many choices
for each vertex and enough vertices for each link. Labels count
links in proportion to their orders, up to rounding.

Give each label in turn $100$ fresh cells on each side. It
succeeds at $v$ if it gets a good cell on both sides. If $r(v)$
earlier labels failed at $v$, put $w(v)=2^{r(v)}$ and
$W=\sum_{v\in J}w(v)$. Give $v$ weight $w(v)+W/|J|$ to control
failures per vertex and per label, respectively. On each side
choose each cell to maximise the weight of vertices for which
it is the first good cell of this label on that side.
Every vertex retains at least $600Q$
good choices among at most $4499Q$, so each choice covers at
least an eighth of the remaining weight. Since the total
weight is $2W$, the weight of failures is at most $4(7/8)^{100}W<W/1000$.

Thus each label fails at fewer than $|J|/1000$ vertices, and
doubling their $w(v)$ increases $W$ by a factor at most $1.001$.
Finally $2^{r(v)}\le|J|(1.001)^Q<2^{Q/4}$ since
$|J|\le1001\cdot10^{16}Q$ and $Q\ge10^{12}$. Each vertex thus
succeeds on at least $3Q/4$ labels. Distribute the remaining cells
arbitrarily to reach $4500$ per label per side, keeping the
prescribed blocks among the outermost $Q$ cells.

\step{Joining cells}
Traverse each link's cells in rank order, using consecutive
edges between adjacent cells and the prescribed connections at
distinguished ends. Use ordinary jumps for all remaining joins.
Between nonadjacent cells the index gap satisfies $g\ge M-2$.
At a nonfirst end the preceding links own
$D_0=M\sum_{\rm preceding} w_i\ge P/10001$
initial ranks, at least $10^{12}M$. The attachment displacement
is at most $2\cdot10^{-8}P<D_0/4000$,
so the jump goes forwards with $g\ge D_0-2-D_0/4000\ge M-2$.
At most $D_0/4000$ intervening indices lie beyond the strip's
index span at an attachment, and none between cells. Within
the span at most four survivors lie outside the strip by the
rank estimate. These losses total at most $g/1000$. Inside the
span \eqref{eq:special} accounts for all deleted indices.

Choose ordinary jumps in order of increasing gap. Keep interiors
in the strip and off the first and last $2S$ ranks of each cell
and of $J$. Enlarge the current index interval by $g+S$ on each
side. The new width is $3g+2S$, so the enlargement meets at most
$10+10g/M$ cells and middle intervals in this strip. Indeed, apart
from the two extreme intersections, each interval lies entirely
inside up to a one-rank displacement.

Any earlier ordinary jump in the strip with an interior vertex
within $S$ of the current interval has both ends in the enlargement
and uses at least one cell end. Each cell supplies at most two
ends. Thus per cell or middle interval the margins cost at most
$4S$ and the earlier interiors at most $8S$. Margins separate the strips. With \eqref{eq:special} we forbid at most
\[
 g/1000+g/2000+20S(10+10g/M)<g/50
\]
indices, so Lemma~\ref{lem:jump} applies with spacing $S$.

\step{Matching to exact lengths}
Delete ordinary interiors and correct again. Cell ends are unchanged
and each cell loses at most $1+2M/S<M/10^6$ vertices by
\eqref{eq:ranks}. Traverse surviving cells along the corrected
path, including the jumps. Link $i$ uses $9000w_i$ cells and
at most $9000w_i+1$ ordinary jumps. Thus its deficit $d_i$ satisfies
\[
 999Mw_i\le d_i\le1002Mw_i,\qquad \sum_i d_i=|J'|,
\]
where $J'$ is the unused middle. Charge each jump interior to
its link, wherever it lies. Every vertex of the reduced strip
outside $J'$ is used once, and link $i$ uses between
$9000Mw_i(1-10^{-6})$ and $9000Mw_i+2(9000w_i+1)$ vertices
of its reduced budget $a_i$.

Give link $i$ exactly $d_i$ slots. Join $v\in J'$ to all slots
of each link with a successful label at $v$. By any one label
of a link, each of its slots misses at most $|J|/1000$ vertices.
If $h>0$ labels of link $i$ succeed at $v$, the link contributes
$d_i\ge999Mw_i\ge999Mh$ neighbours of $v$, giving at least
$999M(3Q/4)$ in total. Since $999MQ\le|J'|\le1001MQ$, both
minimum degrees exceed $|J'|/2$. Hall's theorem gives a perfect matching.

A good cell loses fewer than $M/10^6$ of its $M/10$ witnesses.
Hence each matched $v$ still has an in-neighbour in a left cell
and an out-neighbour in a right cell of its link. From this
in-neighbour follow the link to the first vertex dominated by $v$.
Its predecessor dominates $v$, so insert $v$ between them. This
fixes both ends and preserves the order of all other witnesses.
\end{proof}

\section{The two structural bounds}\label{sec:both}
Lemma~\ref{lem:cap} gives both theorems for $n\le Dk$.
For larger $n$ the long paths from Lemma~\ref{lem:cover} join
successive levels of forests. We use Lemma~\ref{lem:cap} at the
two ends and spend at most $\varepsilon k/2$ extra vertices
between them.

To keep this cost small we group certain intermediate levels.
At each we prescribe few connections and retain the subtrees
joining their attachments. Edge directions may force us to
embed other components far from their level. The next lemma
gives us room to do this for a whole group at once.

\subsection{Separating groups of levels}
Let $\mu$ be a nonnegative measure of finite support on a compact
interval. Call $x$ \emph{$h$-safe} if $\mu(B(x,d))\le d/h$ for
all $d>0$, with closed balls restricted to the interval. If each
point of a closed interval $I$ has a violating ball contained in
$E$, then
\begin{equation}\label{eq:unsafe}
 |I|\le 6h\mu(E).
\end{equation}
Indeed take a finite cover by the corresponding open balls and
greedily keep disjoint closed balls by decreasing radius. Tripling
their radii covers $I$, giving the bound.

We measure distance by the total orders of the paths between
levels. The measure $\mu$ counts vertices and path incidences,
and $\nu$ counts excess. A small ratio $\mu(I)/|I|$ leaves room
to move components. Small uncovered $\nu$ lets us embed the
remaining levels directly.

\begin{lemma}\label{lem:groups}
Fix $K\ge1$, $0<\gamma<1$, and put $J=10^6$,
$R=\lceil6J\log(1/\gamma)\rceil$, $H=K(1000J)^R$.
If both ends are $H$-safe, any nonnegative measure $\nu$ supported on the
finitely many atoms of $\mu$ can be covered up to a fraction
$\gamma$ of its mass by disjoint closed intervals in $R$ rounds.
Each chosen interval $I$ has length $w>0$ and $\mu(I)\le w/K$.
Enlarging each by $10^4w$ on both sides, the enlargements in a
round are disjoint and avoid the domain ends and earlier intervals.
\end{lemma}
\begin{proof}
Suppose all gap ends are $h$-safe, initially $h=H$. Set
$h'=h/(1000J)\ge K$. In a gap of length $L$, split each half
by distance $[D,2D]$ from its end $e$, for $D=L/4,L/8,\ldots$.
Divide each part into $J$ cells of length $t=D/J$. Assign each
remaining atom to one cell containing it.

Enlarge each occupied cell at both ends by less than $t/2$ to
$h'$-safe endpoints. Indeed all candidate points are within $3D$
of $e$, so radii $d\ge D$ give mass at most $(d+3D)/h\le d/h'$.
If a side offered no choice, apply \eqref{eq:unsafe} to a closed
subinterval of length $t/4$ there with $E=B(e,4D)$, obtaining
$t/4\le24Dh'/h<t/4$. The enlarged cell has length $t\le w\le2t$
and mass at most $3D/h\le w/K$.

Even after the further $10^4w$ enlargement every point has distance
between $0.97D$ and $2.03D$ from the nearer gap end. Intersecting
enlargements therefore have equal or consecutive dyadic scales.
There are at most $2J$ per scale in a gap, so a greedy colouring
uses at most $6J$ colours. Choose the colour with greatest total assigned mass, and keep
its intervals before the further enlargement. This covers at least
$1/(6J)$ of the remaining mass. Safe points are not atoms, so
all uncovered mass remains in the open gaps.
All new gap ends are $h'$-safe. Repetition leaves at most
$(1-1/(6J))^R\le\gamma$ of the mass.
\end{proof}

\subsection{From the decomposition to the embedding}
\begin{proof}[Proof of Theorems~\ref{thm:main} and~\ref{thm:strong}]
We count the positions required by the forests and links before
embedding any vertices.

\step{Choice of constants}
The scale $B$ separates levels embedded with the links from
those needing private intervals. Bounding $B$ independently of
$n,k$ lets us choose the end scales before fixing $\delta$.
Set $\gamma=\varepsilon/10^6$, $\lambda=10^{-25}\gamma$.
Choose $t_*$ with $\sum_{t=100}^{t_*}1/(t+1)>10^{36}/\lambda$
and put $A_0=10^{37}2^{t_*}$. With $R,J$ from Lemma~\ref{lem:groups},
choose the spacing $s_a$ for round $a$ and the parameters $K,H$ by
\[
 s_a=10^{20}(10^8)^{R-a}\ (1\le a\le R),\quad
 K=10^{50}s_1^2,\quad H=K(1000J)^R.
\]
For the ends choose scales
\[
 L=\lceil100/\lambda\rceil,\quad E_1=10^4HA_0,\quad
 E_{\ell+1}=10^{30}E_\ell/\lambda,\quad D=10^4E_L.
\]
Take $\delta$ from Lemma~\ref{lem:cap} with $D,\gamma$, then $k$
sufficiently large. Use the given $S$ or a singleton for
Theorem~\ref{thm:strong} alone. For $n\le Dk$ apply that lemma to
$F=T$, using $P(T)=L_\delta$ and $2+\gamma k\le\varepsilon k$.
Henceforth $n>Dk$. We may assume $u(T)>n+2$, since otherwise
$\exc(S)\le k-2$ and $M_\delta\le L_\delta/2$ suffice.

\step{Choosing the long paths}
To control the logarithmic cost of Lemma~\ref{lem:guard}, we
choose $B$ by averaging. Apply Lemma~\ref{lem:cover} to an
$(n+2)$-vertex tournament missing $T$. Discard paths of order
at most four and trim two vertices from each end of every
remaining path. Thus each original path loses at most four vertices.
At most $3032k$ vertices are now off the paths. For the remaining
orders $m_i$ put $U_B=3048k+\sum_{m_i<2\cdot10^{33}B}m_i$,
allowing $16k$ for incidences. Each path contributes at most
$4\cdot10^{33}$ to $\sum_{t\ge100}U_{2^t}/2^t$ by geometric
summation, so the sum is at most $10^{36}k$. By the choice of
$t_*$ some $B=2^t$, $100\le t\le t_*$, satisfies
\begin{equation}\label{eq:scale}
 (t+1)U_B/B\le\lambda k,\qquad U_B\le A_0k.
\end{equation}

\step{Levels and end forests}
Use each path with $m_i\ge2\cdot10^{33}B$ as the interior of
a link, with its two external neighbours as attachments.
Replace each link by an edge and contract each remaining forest
component to a vertex. Give the resulting tree integer levels
increasing by one along each directed edge, with minimum zero.
Let $F_j$ denote the forest at level $j$, $b_j=|F_j|$, $q_j$
its number of link incidences and $u_j=b_j+q_j$. Then
$\sum u_j\le U_B$. Since $n>A_0k$ there is a link, and every
component meets one. At each intermediate level $j$ some component
meets both kinds. Indeed, on a path from a lowest to a highest
level, the first visit to $j+1$ is immediately preceded by
$j-1,j$.

For strip $j$ between $j,j+1$ put $D_j=\sum_{i\text{ in strip }j}m_i$.
Set $x_0=0$, $x_{j+1}=x_j+D_j$ and give $\mu$ mass $u_j$ at
$x_j$. The last coordinate $X=n-\sum b_j$ exceeds $(D-A_0)k$.

At each cut we want to fix all crossing connections, or enough
of the longest ones to allow the remaining attachments anywhere
in the end forest under Lemma~\ref{lem:links}.

By \eqref{eq:unsafe} and $6HA_0<E_1$, choose an $H$-safe point
in each $[E_\ell k,2E_\ell k]$. These points lie inside strips.
If one such strip has at most $r_0=\lceil\lambda k\rceil$ links,
use its point as the left cut $c$. Otherwise two points share a
strip, as fewer than $8k/r_0<L$ strips have more than $r_0$
links. Take the earlier point, at scale $\ell$ say. The $r_0$
longest links there have total interior order at least
\[
 (r_0/(8k))(E_{\ell+1}-2E_\ell)k>10^{25}E_\ell k.
\]
Choose $c'$ from the right by reflection, with its own scale.
Levels $x_j<c$ and the links between them form the left end
forest of order at most $(A_0+2E_\ell)k\le3E_\ell k$. Define
the right end forest similarly for $x_j>c'$. Keep the cut strips
whole, once if they coincide. Levels between the cuts are
\emph{intermediate}.

\step{Deferring leaves}
Recall that $|\HH|\le2/\delta$. At vertices of $\HH$ defer
all original out-leaves in the left forest and in-leaves in the
right, $f$ in total. As link attachments have degree two, each
such leaf stays with its neighbour and is never an attachment.
Let $L_{\rm in}$ count leaves in $L_\delta$ with a neighbour in
either end forest, and put $L_{\rm out}=L_\delta-L_{\rm in}$.
Over the reduced end forests,
\begin{equation}\label{eq:ends}
 \sum_F P(F)\le L_{\rm in}-f+|\HH|,\qquad
 \sum_F\exc(F)\le k-2-f-L_{\rm out}+2|\HH|.
\end{equation}
Indeed new leaves from cutting links have degree-two neighbours
in $T$ by the trimming. Deferral creates new leaves only in $\HH$.
Each high-degree vertex loses at least its number of deferred
leaves minus two in excess, or all its excess if outside the ends.

\step{What stays at each level}
Both ends are heavy. An intermediate level $j$ is light if
$u_j\le B$ and is then handled by Lemma~\ref{lem:links}.
Otherwise it is heavy, and we set $r_j=\lceil u_j/B\rceil$.
We shall fix just enough connections to allow the others to start
farther from the strip. By \eqref{eq:scale} and
$\log_2(u+2)\le(t+3)u/B$ for $u\ge B$,
\begin{equation}\label{eq:cost}
 \sum_{j\text{ intermediate heavy}}(r_j+\log_2(u_j+2))\le10\lambda k.
\end{equation}
On each side of a heavy level order the links by decreasing
length at the ends and arbitrarily elsewhere. Select the first
$r$ incidences (all if fewer) for connections via leaders, with
$r=r_0$ at the ends and $r=r_j$ otherwise. A side with more than
$r$ links is \emph{dense}.

On $[c,c']$ restrict $\mu$ and assign $\nu$-mass
$\sum_{v\in F_j}\exc_T(v)$ to each intermediate heavy level.
Apply Lemma~\ref{lem:groups}, grouping all intermediate heavy
levels in each chosen interval, including those of zero mass.
The ungrouped heavy levels between the cuts have total $\nu$-mass
at most $\gamma k$. At each heavy level retain a forest $F^*$
with a bound $m^*\ge u(F^*)$ as follows.
\begin{itemize}
\item At an end retain the reduced forest with the bound of
Lemma~\ref{lem:cap}. At an ungrouped intermediate level retain
$F_j$ with $m^*=b_j+500(\exc(F_j)+2)$.
\item At a grouped level keep the minimal subtree spanning selected
attachments in each component having any. All leaves are selected,
so $\exc(F^*)\le2r_j$. Take $m^*=|F^*|+500(2r_j+2)$ by the
forest bound in Section~\ref{sec:common}.
\end{itemize}

\step{Local and remote components}
At a grouped level each component $U$ of $F_j-F^*$ has at most
one edge to $F^*$. Place $U$ on the left if this edge points
towards $F^*$ and on the right if it points towards $U$. With
no such edge choose any dense side, which exists since $U$ then
has an unselected incidence.

On a dense side place $U$ locally in the strip. Otherwise place
it remotely beyond the group. All its links are then on the
opposite side, since every incidence on the chosen side was
selected. For each such link make a \emph{return}, a jump between
its attachment in $U$ and a distinct free vertex at the heavy
level. The jump goes from $U$ on the left and towards $U$ on
the right. The free vertex replaces the attachment for the rest
of the link.

\step{Counting all positions}
At each heavy level with $s$ returns allocate a private interval
of order $m^*+s+e$, where $e=\lceil10^9(r+\log_2(m^*+2))\rceil$.
Deduct seven from $m_i$ per selected end and three per return,
leaving $p_i\ge10^{33}B$. Allocate strips and light levels as
in Lemma~\ref{lem:links}, enlarging each strip by the orders of
its local components. A group's span runs from the start of its
first private interval to the end of its last. Add $L_I$ ranks
just before it and $R_I$ just after, counting remote vertices
plus two per return on each side. Allow $f$ more ranks between
the end forests.

These extra ranks specify only the number of deletions on each
side. We choose the vertices from large neighbourhoods and read
the interval lengths in the corrected order after each round.

The table counts deletions outside private intervals before we
apply Lemma~\ref{lem:links}.
\begin{center}
\begin{tabular}{@{}lrrr@{}}
\hline
 & Change in strip order & Private ranks used & Ranks deleted\\
\hline
Selected incidence & $-7$ & $7$ & $0$\\
Return & $-3$ & $1$ & $2$\\
Local vertex & $+1$ & $0$ & $1$\\
Remote vertex & $0$ & $0$ & $1$\\
Deferred leaf & $0$ & $0$ & $1$\\
\hline
\end{tabular}
\end{center}
By Lemma~\ref{lem:guard}, $e$ covers the leader and six interior
vertices per selected incidence. A return uses one of the $s$
free vertices and two extra ranks. Local vertices count only in
the enlarged strip, remote vertices and deferred leaves only in
the extra ranks. With $l$ selected incidences at a heavy level,
the total order $N$ satisfies
\[
 N-n=\sum_{\rm heavy}(m^*-|F^*|+e-7l)\ge0
\]
since $l\le2r$. At intermediate heavy levels $m^*\le3000u_j$.
By \eqref{eq:cost} their $e$ sum to at most $10^{12}\lambda k$,
and the two end terms to at most $10^{11}\lambda k$ for large $k$
since $D$ is fixed. Intermediate forest surpluses total at most
$500\gamma k+30000\lambda k$ by the uncovered mass bound and
\eqref{eq:cost}. Consequently
\[
 N\le n+\sum_{\rm ends}(m^*-|F^*|)+501\gamma k .
\]
The ends are disjoint induced forests of order at most $Dk$.
Using the first estimate of Lemma~\ref{lem:cap} gives
$N\le n+\exc(T)-\exc(S)+503\gamma k$. The second and
\eqref{eq:ends} give
\[
 N\le n+k-2-0.1(k-L_\delta)-(f+L_{\rm out})
               +503\gamma k+3.8+1.9|\HH|.
\]
Each $v\in\HH$ contributes at least $\min\{l^+(v),l^-(v)\}$ to
$f$ if in an end forest, and to $L_{\rm out}$ otherwise. Hence
$f+L_{\rm out}\ge M_\delta$. Both target bounds follow for
large $k$ once we embed in order $N$.

\step{Fixing the two ends}
Take a median order of an arbitrary $N$-vertex tournament.
Embed both reduced forests in the extreme private intervals by
Lemma~\ref{lem:guard}. At scale $\ell$ the private interval has
order at most $10E_\ell k<N/100$ since $m^*-|F^*|\le2k$.
Place deferred leaves in the middle half of the order. From
either end forest this window has at least $N/2-1$ indices
after a gap of at most $N/4+1$, so \eqref{eq:window} gives
over $N/10$ neighbours of the required sign. Spacing $10^8s_1$
is possible since $2\cdot10^8s_1 k<N/10$. Delete these images
and correct, leaving both extreme intervals unchanged.

\step{Placing remote components}
Each strip, enlarged or not, has order in $[0.99D_j,1.02D_j]$.
Indeed each link loses at most fourteen, each light end contributes
at most $B$, and at a dense intermediate end of level $i$ we have
$D_j\ge2\cdot10^{33}Br_i\ge2\cdot10^{33}u_i$.
Thus private intervals are separated in rank by at least $0.99$
times their coordinate separation, using the cuts as coordinates
for the ends since we kept the cut strips whole.

Initially only the extreme private intervals are in use. After
each round omit its extra ranks from the layout. Our invariant
is that each private interval in use retains the same vertices
in the same order at the ranks prescribed by the updated layout.

In round $a$ set $d=s_a$ and work in one corrected order.
For a group from interval $I$ of length $w$,
$1\le\sum_{x_j\in I}u_j\le w/K$. Intermediate private intervals
have order at most $10^{13}u_j$ since $s\le q_j$. Light levels between strips contribute at most $\sum_{x_j\in I}b_j$.
No other group's extra ranks intervene, so the span has at most
$1.03w+10^{13}w/K\le2w$ ranks. The smallest and largest indices
$i_-,i_+$ in the span differ by at most $3w$ by \eqref{eq:ranks}.
By Lemma~\ref{lem:groups} and the rank lower bound, earlier
private intervals in use are over $9000w$ indices away. Two
spans in this round are separated by more than $9000$ times
the sum of the lengths of their defining intervals. Thus the
regions $[i_--3000w,i_++3000w]$ are mutually more than $d$ apart
and avoid those earlier intervals and the first and last two indices.

Embed each retained forest of this group in its private interval
using Lemma~\ref{lem:guard}, assigning $s$ free vertices to the
returns. Mark remote images and return interiors for deletion,
keeping spacing $d$ from each other and earlier deletions.
Earlier spacing is at least $10^8d$. Including temporary choices
we need at most $\sum_{x_j\in I}(3b_j+2q_j)\le3w/K$ indices,
so \eqref{eq:spacing} excludes at most
\[
 2d\left(7000w/(10^8d)+3+3w/K\right)<w/100
\]
in this region since $w\ge K$. For a left remote component $U$,
the window $[i_--3000w,i_--500w]$ has at least $2500w-1$
indices after a gap of at most $503w+3$ from its neighbour in
$F^*$. By \eqref{eq:window} this gives over $900w$ in-neighbours.
Embed $U$ there with spacing $d$. Reflect for the right side.
For each return the index gap $g\ge500w-1$ is in the right
direction. Forbid also $[i_--10,i_++10]$, giving fewer than
$4w<g/50$ exclusions. Lemma~\ref{lem:jump} with spacing $d$
places both interiors on the component's side of the span.

Delete this round's marks simultaneously and correct. Within
each group's region exactly $L_I$ deletions precede its span
and $R_I$ follow it. The region misses all other current spans
and all earlier private intervals. Thus for every private
interval now in use, the number of deletions to its left equals
the number of extra ranks omitted to its left. No new swap meets
the interval, so its vertices retain their order and shift left
by exactly this number. This proves the invariant.

\step{Placing local components}
Use Lemma~\ref{lem:guard} at all ungrouped intermediate heavy
levels. For local components on one side of level $j$, put
$u=u_j$ and take ranks at distances $[10^{19}u,4\cdot10^{19}u]$
from the near end in that enlarged strip. The dense-side bound
separates these windows by more than $10^{13}$ indices.
If $U$ has a neighbour in the private forest, the window has at
least $3\cdot10^{19}u$ ranks after a gap of at most
$10^{19}u+10^{13}u+2$ from its image. Thus \eqref{eq:window} gives
over $10^{18}u$ candidates of the required sign. Otherwise the
whole window is available. Its index span is below $5\cdot10^{19}u$
and earlier deletions have spacing at least $10^{20}$.
Choosing $3|U|$ candidates per component at spacing $10^{13}$
also from earlier deletions excludes at most
$2\cdot10^{13}(5\cdot10^{19}u/10^{20}+3+3u)<10^{16}u$
indices by \eqref{eq:spacing}. Embed the components and delete
their images simultaneously. Each strip loses exactly its
enlargement and correction preserves private intervals and strip ends.

\step{Checking the link hypotheses}
The deletions have spacing at least $10^{13}$ and avoid the first
and last two indices. Each strip now has its prescribed length.
At a heavy end the first leader is adjacent to the strip and only
earlier leaders intervene for each later one. An unselected incidence
at an intermediate level has allowed displacement at least
$10^{-8}r_j10^{33}B\ge10^{25}u_j$. A private endpoint, including
one for a return, lies within $10^{13}u_j$ ranks. A deleted local
attachment was within $4\cdot10^{19}u_j+10^{13}u_j+2$ ranks
even across the private interval, hence within $10^{22}u_j$
indices of the unchanged strip end by \eqref{eq:ranks}.
At an end forest with an unselected incidence, the selected links
satisfy $\sum p_i>10^{24}E_\ell k$ by the cut choice and $p_i\ge m_i-14$.
Thus the allowed displacement exceeds the private interval.
Light levels satisfy both incidence requirements by construction.
Lemma~\ref{lem:links} now applies. The leader paths and returns
restore exactly the vertices deducted at each end of each link.
\end{proof}

\section{Reattaching the leaves}\label{sec:round}
In Lemma~\ref{lem:branches} independent rounding sufficed for a
host of order $O(k)$. For Theorem~\ref{thm:linear} we need an
error governed mainly by the size of the reserve.

\begin{lemma}\label{lem:reserve}
There is an absolute constant $K_1$ such that for every tournament
$G$ of order $N$, every integer $1\le t\le N$ and either choice
of sign $\sigma\in\{+,-\}$ there is a set $A$ of exactly $t$
vertices with
\[
 |N^\sigma(x)\cap A|\ge
 \frac{t}{2}-K_1\sqrt{t\log(2N/t)}
 \qquad\text{for every }x\notin A .
\]
\end{lemma}
\begin{proof}
Unsubscripted logarithms are natural. By Spencer's discrepancy
theorem~\cite{Sp}, for $m\ge d\ge1$ sets on $d$ elements there
is a signing by $\pm1$ with every set sum of absolute value at
most $K_0\sqrt{d\log(2m/d)}$, for an absolute $K_0\ge1$.
Put $K_1=25K_0$.

Apply Lemma~\ref{lem:comparison} with mass $t$ and
$F_x(p)=\sum_{y\in N^\sigma(x)}p_y$. We control the sums on
$m=N+1$ sets, the $N$ neighbourhoods and $V(G)$.
Following Lov\'asz, Spencer and Vesztergombi~\cite{LSV}, round
down to multiples of $2^{-J}$ with $2^J>N$, losing less than one
per sum. For $j=J,\ldots,1$, restrict the sets to the $d$
coordinates that are odd multiples of $2^{-j}$. If $d>0$, apply
Spencer's theorem there (allowing repetitions) and add $2^{-j}$
times the signs. Reverse all signs if necessary to keep the total
mass from increasing. This gives multiples of $2^{1-j}$ in
$[0,1]$ and preserves integral coordinates.

At step $j$ each active coordinate has mass at least $2^{-j}$,
so $d\le2^jt$. With $L_t=\log(2N/t)$, the bound
$a\log(b/a)\le b/\mathrm e$ gives
\[
 d\log(2m/d)\le d\log(4N/t)+t/\mathrm e
 \le 3\cdot2^j t L_t .
\]
Thus the error on every sum is bounded by
\[
 1+K_0\sqrt{3t L_t}\sum_{j\ge1}2^{-j/2}
 \le 8K_0\sqrt{t L_t}=:E .
\]
The resulting set $A_0$ has $t-E\le |A_0|\le t$. If $t\le E$
the assertion is trivial. Otherwise extend $A_0$ to any $t$-set
$A$. Averaging the scores in $G[A_0]$ and using
\eqref{eq:comparison} gives, for each $x\notin A$,
\[
 |N^\sigma(x)\cap A|\ge |N^\sigma(x)\cap A_0|
 \ge (|A_0|-1)/2-2E\ge t/2-K_1\sqrt{tL_t}.\qedhere
\]
\end{proof}

Fix $k\ge4$, $n\ge Ck$, $L=\log(2n/k)$. With $K_1,p_0$ as in
Lemma~\ref{lem:reserve} and Corollary~\ref{cor:distinct}, let
\[
 w=\lceil10^3K_1\sqrt{kL}\rceil+\lceil\log_2(2n+2)\rceil+1000p_0,
 \qquad W=10^6w .
\]
Choose $C\ge10^6$ large enough that $W\le10^{-10}\sqrt n$
uniformly. Indeed, for $x=n/k$, $\log(2x)/x\to0$ and
$(\log n+p_0)/\sqrt n\to0$.

\begin{lemma}\label{lem:uniform}
Every oriented tree $U$ of order $2\le n'\le n$ with $k'\le5k$
leaves satisfies $u(U)\le n'+k'-2+W$. If $p(U)>W$ then
$u(U)\le n'+k'-2$.
\end{lemma}
\begin{proof}
We allow $5k$ leaves for the substitutes in Lemma~\ref{lem:cover}.
If $w\ge k/100$ then $W\ge10^4k>500k'\ge p(U)$ and the crude
bound suffices. Otherwise put $t=2q+5w$ for any integer $0\le q\le5k$.
In any tournament of order $t\le N\le2n$, Lemma~\ref{lem:reserve}
gives, for either sign, a $t$-set in which each outside
vertex has at least $q$ neighbours of that sign. Indeed $t\le11k$,
so $t\log(2N/t)\le11k\log(4n/k)+k/\mathrm e\le23kL$ by the
same logarithmic bound, and $K_1\sqrt{23kL}\le w$.

Write $p=p(U)$. Retain one leaf at each neighbour, deleting
$q_+$ out-leaves and $q_-$ in-leaves, $k'-p$ in all. The remaining
tree $U_*$ has order $n_*=n'-k'+p$. For $n'\ge3$ and $p\ge2$
each leaf neighbour retains a non-leaf neighbour, so $U_*$
has $p$ leaves with distinct neighbours. Otherwise it is a single
edge. Corollary~\ref{cor:distinct} and the crude bound for $p<p_0$
give $u(U_*)\le n_*+0.92p+1000p_0$.

Take a tournament of order
\[
 u(U_*)+2(k'-p)+10w
 \le n'+k'-2+10w+1000p_0+2-0.08p.
\]
Since $10w+1000p_0+2<0.08W$, this order is at most
$n'+k'-2+W\le2n$, and at most $n'+k'-2$ if $p>W$.
Reserve $2q_++5w$ vertices for out-leaves and then $2q_-+5w$
for in-leaves in the remaining tournament. Embed $U_*$ outside
both reserves. Each parent has at least $q_\pm$ neighbours of
the required sign in its reserve. When attaching a leaf of that
sign, at most $q_\pm-1$ have been used.
\end{proof}

\section{Eliminating the error}\label{sec:last}
For $k=2,3$ the results cited in the introduction suffice.
Suppose $k\ge4$ and a tournament $G$ of order $N=n+k-2$ misses
$T$. By Lemma~\ref{lem:uniform}, $p=p(T)\le W$.
Lemma~\ref{lem:cover} gives at most $8p$ directed paths forming
a family $\QQ$ that misses at most $30W$ non-leaves and $3000k$
vertices in all. Fix a longest path $Q\in\QQ$, of order
\begin{equation}\label{eq:long}
 P\ge(n-3000k)/(8p)\ge n/(10W)\ge10^9\sqrt n.
\end{equation}
We shall keep $Q$ intact until we embed the central part of $T$.

\subsection{Restoring a shortened path}
Call $Z$ in a tournament \emph{suitable} if it induces a strong
tournament and each outside vertex has both an in- and an
out-neighbour in $Z$. Every superset of $Z$ then induces a strong
tournament. Recall that every strong tournament of order at least
three has a directed Hamilton cycle~\cite{Camion}.

\begin{lemma}\label{lem:insert}
Let $v_1\ldots v_j$ be a directed path and $\Gamma$ a disjoint
directed cycle of order $t$ in a tournament. If $j\ge 2t-1$ and
each $v_i$ has both an in-neighbour and an out-neighbour on
$\Gamma$, there is a directed path from $v_1$ to $v_j$ with
vertex set $\{v_1,\ldots,v_j\}\cup V(\Gamma)$.
\end{lemma}
\begin{proof}
Let $\sigma$ denote cyclic succession and let $A_i$ be the set
of out-neighbours of $v_i$ on $\Gamma$. If $\sigma(w)\in A_i$
and $w\notin A_{i+1}$, insert the cycle from $\sigma(w)$ through
$w$ between $v_i$ and $v_{i+1}$. Otherwise
$A_i\subseteq\sigma(A_{i+1})$ throughout. The sizes are
nondecreasing between $1$ and $t-1$, so $j\ge2t-1$ forces three
consecutive equal sizes. Hence
$A_i=\sigma(A_{i+1})=\sigma^2(A_{i+2})$ for some $i$.

Choose $x\in A_i$ and $y\notin A_i$ with $\sigma(x)\notin A_i$
and $\sigma(y)\in A_i$. Cut $\Gamma$ just before $x$ and $y$.
Insert the path from $x$ through $\sigma^{-1}(y)$ at $v_iv_{i+1}$
and the path from $y$ through $\sigma^{-1}(x)$ at $v_{i+1}v_{i+2}$.
Indeed $\sigma^{-1}(y)\notin A_{i+1}$, $y\in A_{i+1}$
and $\sigma^{-1}(x)\notin A_{i+2}$. The two paths partition
$V(\Gamma)$.
\end{proof}

Here is how we absorb the error $W$ of Lemma~\ref{lem:uniform}.

\begin{lemma}\label{lem:restore}
Let $F\subseteq T$ be a forest containing $Q$. If a tournament $C$
of order at least $|F|+\exc(F)$ has a suitable set $Z$ of order
at most $20\sqrt n$, then $C$ contains $F$.
\end{lemma}
\begin{proof}
Complete $F$ to a tree as in Section~\ref{sec:common}, preserving
excess and the interior of $Q$. Replace a subpath of $Q$ with
$t=|Z|+W$ internal vertices by a forward edge. By \eqref{eq:long}
the shortened path has order $P-t\ge2t-1$. The tree still has
$\exc(F)+2\le k$ leaves. Lemma~\ref{lem:uniform} embeds it
outside $Z$ since $|C|-|Z|\ge |F|-t+\exc(F)+W$.

At least $W$ vertices outside $Z$ remain unused. Together with
$Z$, any $W$ of them induce a strong tournament of order $t$.
Take a Hamilton cycle in it. Each vertex of the shortened path
has neighbours of both signs on the cycle, already in $Z$. Lemma~\ref{lem:insert}
restores $Q$ with both ends fixed, since its internal vertices
have no other incident edges in the completed tree.
\end{proof}

\subsection{Choosing the two prefixes}
We shall embed a prefix on each side and leave a forest containing
$Q$ for the centre. Root the underlying tree at an internal vertex
of $Q$. Put
$v\notin Q$ in $L$ if it sends an edge to its parent and in $R$
otherwise. All cross edges of $(L,Q,R)$ go forwards. Each other
path of $\QQ$ lies on one side, since its vertices have in- and
out-degree one and the route to $Q$ leaves at an end.

If $v\notin Q$ has $e$ children on its own side put
$\beta(v)=(e-1)_+$. Thus $e$ is the in-degree in $T[L]$ on the
left and the out-degree in $T[R]$ on the right. Write
\[
 f(I)=|I|+\sum_{v\in I}\beta(v),\qquad a_0=f(L),\qquad b_0=f(R).
\]
Since $\beta(v)\le\exc_T(v)$, we have $a_0+P+b_0\le N$.
Order $L$ topologically and $R$ in reverse topological order,
with the leaves of $T$ first on each side and each other path
consecutive in the corresponding order (contract these paths
first). A left prefix $I$ has no entering edge, a right prefix
no leaving edge.

Every nonempty prefix $I$ embeds on $f(I)$ vertices. Indeed,
on the left, out-degrees are at most one, so each nontrivial
component is an in-arborescence, directed towards its root.
All in-neighbours are retained. In a component of order $m$
with $q$ vertices of in-degree zero, summing in-degrees gives
a $\beta$-sum of $(m-1)-(m-q)=q-1$.
Such an arborescence embeds on $m+q-1$ vertices
by~\cite[Theorem~12]{DH} (see also~\cite[Theorem~2.3]{BM},
reversing arcs). For $q=1$ use a directed Hamilton path. Embed
components on disjoint sets, using one vertex per singleton.
Reverse directions on the right.

\step{A cut yielding an embedding}
Suppose $G$ splits as $A,X,B$ with $A\to B$, $|A|\ge a_0$,
$|B|\ge b_0$, $s=|X|\le P$. If nonempty, let $X$ have a directed
Hamilton path whose first vertex is dominated by $A$ and whose
last dominates $B$. This is impossible. Indeed set $t=\min\{P-s,|A|-a_0\}$, add the first $t$ vertices
of $Q$ to $L$ and the last $P-s-t$ to $R$. Then
$a_0+t\le|A|$ and $b_0+P-s-t\le|B|$ by the bound on $N$. The predecessor
and successor of $Q$ are in $L,R$ respectively. Extending their
rooted components along $Q$ costs one per vertex by the same
arborescence bound, so both forests fit. Place the middle $s$
vertices on $X$, or join directly if $s=0$.

\step{Marking forbidden positions}
Only the ends of a connecting path are guaranteed the required
edges to the outer set and the centre. We must use the whole
path or pay for its order from the decrease in excess. We mark
positions to exclude cuts where neither is guaranteed.

On each side replace each vertex $v$ in order by a block of
$1+\beta(v)$ consecutive positions, numbering positions from one.
Let $E$ be the non-leaves outside the interiors of the paths of
$\QQ$. Then $p\le |E|\le30W+16p$, since each internal vertex
has two non-leaf neighbours. Mark the first and last positions
of every $v\in E$ on that side. In the initial run of $l$ leaves
mark the last position if nonempty, the first $\min\{l,p\}$
positions and all $p+2^j\le l$ for integers $j\ge0$.
There are at most $2|E|+p+2+\log_2 n\le100W$ marks per side.

For an outer set of order $a$ and a connecting path of order $s\ge0$,
call $(a,s)$ \emph{admissible} if $a+s$ is at most the side's
weight and $(a,a+s]$ avoids marks. Take the longest prefix $I$
with $f(I)\le a$. The segment $S$ is empty except in the last
case. The unused capacity is $\omega=a+s-f(I)-|S|$.
\begin{itemize}
\item If $s=0$ or the interval meets the block of a vertex of
$E$, any positive $\omega$ is at most $\beta(v)$ at the next
vertex $v$. For $s=0$ this follows by maximality. Otherwise the
interval lies strictly inside that block since both ends are
marked, so $a+s<f(I)+1+\beta(v)$.
\item If the nonempty interval lies among the initial $l$ leaves,
$I$ consists of the first $a$ leaves, $a\ge p+1$ and $\omega=s\le a-p$.
Indeed, $2^j\le a-p<2^{j+1}$ implies $a+s<p+2^{j+1}$ even
when the next power lies beyond $l$.
\item Otherwise, since the path ends are marked, the interval
consists of internal vertices of one path in $\QQ\setminus\{Q\}$.
They have unit weight, so $f(I)=a$. Use them as $S$, giving $\omega=0$.
\end{itemize}

\step{Counting each unit of excess once}
For admissible choices on both sides, with prefixes $I,J$,
segments $S_L,S_R$ and $F=T-(I\cup J\cup S_L\cup S_R)$, we have
\begin{equation}\label{eq:charge}
 \omega_L+\omega_R+\sum_{v\in I\cup J}\beta(v)
 \le\exc(T)-\exc(F).
\end{equation}
At each vertex off $Q$ with children select all but one child
edge, omitting a same-side edge whenever possible. Select none
at $Q$. A vertex $v\notin Q$ has $d_T(v)-1$ children, so exactly
$\exc_T(v)$ edges are selected at $v$, of which $\beta(v)$
lead to children on its own side.

Charge each selected edge whose child lies in a prefix to its
parent $v$. It is one of the $r_v$ edges lost there. Thus $v$
receives at most $\min\{\exc_T(v),r_v\}$ charges, covered by
\eqref{eq:loss} even if $v$ itself is removed.

On the left the same-side children of vertices in $I$ and of
the next vertex, if any, all lie in $I$. The selected edges to
these children pay for $\sum_{v\in I}\beta(v)$ and any $\omega_L$ charged to
the next vertex. In the leaf case $\beta$ vanishes on $I$ and
at least $a-p$ leaf edges are selected, enough for $\omega_L$,
since each neighbour omits at most one, even at the ends of $Q$.
The right side uses only edges with children in $J$, so the
charges are disjoint even at a common parent. This proves \eqref{eq:charge}.

\subsection{Distance layers and the final embedding}
We seek a partition $A,P_L,C,P_R,B$ of $G$ with $A\to C\to B$
and $A\to B$. Each of $P_L,P_R$ is empty or a directed path
whose first vertex is dominated by the preceding set and whose
last dominates the next. We need $(|A|,|P_L|)$ and $(|B|,|P_R|)$
admissible on their respective sides and a suitable set in $C$
of order at most $20\sqrt n$.

We cut at groups of four distance layers. Between the cuts,
marks bound the number of small groups by $O(W)$ and the total
order bounds the number of large groups by $O(\sqrt n)$. This
gives a short cycle from which to build $Z$.

Order the strong components of $G$ forwards. Let $H$ contain
the $a_0$th vertex ($Q$ has a predecessor), with $g$ vertices
before $H$ and $h$ after it. Then $g<a_0$ and $h<b_0$, since
otherwise cutting after $H$ gives an embedding with $s=0$.
Thus $m=|H|=N-g-h>N-a_0-b_0\ge P$. Use the admissible pairs
$(g,0),(h,0)$ on sides with no further cut.

Put $\ell=\lceil\log_2(m+1)\rceil\le W$. Every subtournament
of $H$ has a set of at most $\ell$ vertices dominating the rest.
Choosing a vertex of maximum out-degree and continuing on its
in-neighbours at least halves the order. The dual holds too.

Let $d$ be the maximum directed distance in $H$. If $d\le7$,
take $C=H$. For each vertex of the two dominating sets take shortest
paths to and from a fixed vertex. Their union is strong
and suitable by the two domination properties. Each pair adds at
most thirteen vertices besides the fixed one, giving order at
most $1+26\ell\le20\sqrt n$.

\step{Candidate cuts for $d\ge8$}
Take a shortest directed path $x_d\cdots x_0$ of length $d$ in $H$
and put $\mathcal L_t=\{v\in H:\operatorname{dist}_H(v,x_0)=t\}$.
Since an edge decreases distance to $x_0$ by at most one,
$\mathcal L_t\to\mathcal L_{t'}$ for $t'\ge t+2$.
A positive multiple $i$ of eight with $i\le d-5$ is \emph{narrow}
if layers $i-1$ through $i+2$ have total order at most
$b=\lceil\sqrt{8m}\rceil$.

Order the strong components on layers $i-1,i$ forwards. Let
$X_i$ be their union from the first component meeting layer $i$
onwards. Let $A_i$ consist of all remaining vertices through
layer $i$, and $B_i$ of the higher layers. Then $A_i\to B_i$.

There is a Hamilton path in $X_i$ from layer $i$ to $i-1$.
Indeed the last component meets $i-1$ since each vertex of layer
$i$ has an out-neighbour there. If $X_i$ is strong, cut a Hamilton
cycle at an edge from $i-1$ to $i$. Otherwise concatenate component
paths, breaking cycles at the prescribed ends in the extreme
components and using singletons directly. The first vertex is
dominated by $A_i$ and the last dominates $B_i$.

Put $a_i=g+|A_i|$, $s_i=|X_i|$ and
$c_i=|\mathcal L_{i+1}|+|\mathcal L_{i+2}|$. We allow $c_i$
extra positions on the left in case we append part of these layers
to $X_i$. For narrow $i$ we cannot have both $a_i\ge a_0$ and
$a_i+s_i\le N-b_0$, since $s_i\le b\le P$ would give an embedding
by the cut criterion above. The intervals
\[
 (a_i,a_i+s_i+c_i]\qquad\text{and}\qquad
 (N-a_i-s_i,N-a_i]
\]
are disjoint within each family. Indeed, $a_i+s_i+c_i$ counts
through layer $i+2$ including the $g$ exterior vertices, and the
next $a_j$ counts through at least $i+6$.

Choose the largest narrow $i$ with $(a_i,s_i+c_i)$ admissible
on the left and the smallest narrow $j$ with $(N-a_j-s_j,s_j)$
admissible on the right. Omit nonexistent cuts. If both exist,
$a_i+s_i+c_i\le a_0<N-b_0\le a_j$, so $i<j$.

Consider a narrow $t$ strictly between the cuts, ignoring absent
bounds. If $a_t+s_t+c_t\le a_0$ or $a_t\ge N-b_0$, the corresponding
interval contains a mark by extremality. Otherwise the left interval
contains $a_0$ if $a_t<a_0$. For $a_0\le a_t<N-b_0$ the cut criterion
forces $a_t+s_t>N-b_0$, so it contains $N-b_0$. Disjointness
bounds the number $q$ of such indices by $200W+2$.

\step{The central component}
At a left cut use $A_i$ and the path on $X_i$, at a right cut
$B_j$ and the path on $X_j$, adding the exterior components to
the respective outer sets. The remaining set $Y$ in $H$ consists
of layers $\alpha=i+1$ through $u=j-2$ together with
$A_j\cap\mathcal L_{j-1}$. Without a left cut start at $\alpha=0$,
and without a right cut end at $u=d$ with no extra layer.
In all cases $u-\alpha\ge3$.

The cycle $x_u\cdots x_\alpha x_u$ lies in the last strong
component $C$ of $Y$. Indeed vertices through layer $u-2$
dominate $x_u$ and higher vertices can descend within $Y$ to
that layer. Since $x_\alpha$ dominates layers from $\alpha+2$
onwards, $U=Y\setminus C$ lies in the bottom two layers, and
$U\to C$. For $\alpha=0$ we have $U=\varnothing$. To see this,
for $y$ in layer one take the first layer-one vertex on a shortest
path from $x_d$ to $y$. It is reached after at least $d-1$ steps
out of at most $d$, from a layer-two vertex dominated by $x_0$.
Thus $x_0$ reaches $y$ in at most three steps within layers
zero to two.

If $U\ne\varnothing$, append a Hamilton path of $U$ to the left
path, whose last vertex in layer $i-1$ dominates $Y$. This adds
at most $c_i$ vertices, so the actual interval is still admissible.
The right path, if present, starts at a vertex dominated by
$C\subseteq A_j$. All other directions follow from the cuts and
component order.

\step{A small suitable set}
Start $Z$ with the cycle in $C$. Vertices through layer $u-2$
dominate $x_u$. In the higher layers of $Y$ choose at most
$\ell$ vertices so that every other vertex there sends an edge
to one of them. From each chosen vertex descend to layer $u-2$,
then go to $x_u$. This adds at most $4\ell$ vertices and keeps
$Z$ strong since $x_\alpha$ dominates each starting vertex.

It remains to ensure that $Z$ dominates $C\setminus Z$.
For $\alpha>0$ add all vertices of $C$ in layers $\alpha,\alpha+1$,
at most $b$ by narrowness. Their first strong component receives
an edge from a higher vertex of $C$ by strong connectivity.
Add this vertex too. It is dominated by $x_\alpha$ and reaches
both layers, which dominate $x_u$. For $\alpha=0$ choose at most
$\ell$ vertices of layer one dominating the rest of that layer
and add the paths from $x_0$ found above. Each chosen vertex
dominates $x_0$.
In either case $Z$ is suitable in $C$.

Among the multiples of eight in $[\alpha+1,u-5]$ at most $q$
are narrow. The others use disjoint sets of at least $b+1$
vertices. Thus $(u-\alpha-12)/8\le q+m/(b+1)$. Since
$m\le2n$, $q\le200W+2$ and $\ell\le W\le10^{-10}\sqrt n$,
\[
 |Z|\le u-\alpha+2+b+7\ell
 \le 8m/(b+1)+8q+b+14+7\ell\le20\sqrt n.
\]

\begin{proof}[Conclusion of the proof of Theorem~\ref{thm:linear}]
Embed the admissible prefixes $I,J$ in $A,B$, respectively.
Each nonempty segment uses its whole connecting path. An unused
path is counted in $\omega_L$ or $\omega_R$. Thus for the
remaining forest $F$, \eqref{eq:charge} gives
\[
 |C|-|F|=N-n-\sum_{v\in I\cup J}\beta(v)-\omega_L-\omega_R
 \ge\exc(F).
\]
Since $F$ contains $Q$, Lemma~\ref{lem:restore} embeds $F$ in $C$.
A nonempty $S_L$ lies inside a single path with predecessor in
$I$ and successor in $F$. Embed it on $P_L$, and likewise $S_R$
on $P_R$ from $F$ towards $J$. The ends have the required directions. Since $I$ has no entering
edge and $J$ no leaving edge, $A\to C\to B$ and $A\to B$ give
all other cross edges. This yields a copy of $T$, a contradiction.
\end{proof}

\ifx\AcknowledgementText\empty\else
\section*{Acknowledgements}
\AcknowledgementText
\fi
\ifx\FundingText\empty\else
\section*{Funding}
\FundingText
\fi
\ifx\InterestText\empty\else
\section*{Declaration of competing interest}
\InterestText
\fi

\section*{Declaration of generative AI use}
OpenAI's ChatGPT was used to help reorganise the manuscript,
develop and check alternative arguments for the path and
reservation lemmas, derive corollaries, and edit the English
and \LaTeX{} source.

\end{document}